\documentclass[11pt]{article}
\usepackage[margin=1.04in]{geometry}
\usepackage[T1]{fontenc}
\IfFileExists{lmodern.sty}{\usepackage{lmodern}}{}
\usepackage{amsmath,amssymb,amsthm,mathtools,xcolor}
\IfFileExists{microtype.sty}{\usepackage{microtype}}{}
\definecolor{blueink}{HTML}{153F5D}
\usepackage[colorlinks=true,linkcolor=blueink,citecolor=blueink,urlcolor=blueink,bookmarksdepth=2]{hyperref}
\hypersetup{pdftitle={Matrix universes, tensor-product operads and relative spectra of units},pdfauthor={Andrei V. Ershov}}
\newtheorem{thm}{Theorem}[section]
\newtheorem{prop}[thm]{Proposition}
\newtheorem{lem}[thm]{Lemma}
\newtheorem{cor}[thm]{Corollary}
\theoremstyle{definition}
\newtheorem{ex}[thm]{Example}
\theoremstyle{remark}
\newtheorem{rem}[thm]{Remark}
\newcommand{\Z}{\mathbb Z}
\newcommand{\Q}{\mathbb Q}
\newcommand{\C}{\mathbb C}
\newcommand{\R}{\mathbb R}
\newcommand{\N}{\mathbb N}
\newcommand{\U}{\mathcal Q}
\newcommand{\Op}{\mathcal L_{\otimes}}
\newcommand{\E}{\mathcal E}
\newcommand{\Cat}{\mathcal C}
\newcommand{\Pos}{\mathcal P}
\newcommand{\Fr}{\mathcal F}
\newcommand{\Mon}{\mathcal M}
\newcommand{\KO}{\mathrm{KO}}
\newcommand{\KU}{\mathrm{KU}}
\newcommand{\ku}{\mathrm{ku}}
\newcommand{\PU}{\mathrm{PU}}
\newcommand{\gl}{\mathrm{gl}_1}
\newcommand{\GL}{\mathrm{GL}_1}
\newcommand{\pic}{\mathrm{pic}}
\newcommand{\gp}{\mathrm{gp}}
\newcommand{\id}{\mathrm{id}}
\newcommand{\sg}{\mathbb S}
\newcommand{\Sp}{\mathrm{Sp}}
\newcommand{\End}{\operatorname{End}}
\newcommand{\Aut}{\operatorname{Aut}}
\newcommand{\Emb}{\operatorname{Emb}}

\newcommand{\Gr}{\operatorname{Gr}}
\newcommand{\fib}{\operatorname{fib}}
\newcommand{\cof}{\operatorname{cofib}}
\newcommand{\Tel}{\operatorname{Tel}}
\newcommand{\Map}{\operatorname{Map}}

\newcommand{\cmt}{\mathrm{CMon}(\mathcal S)}
\newcommand{\arx}[1]{\href{https://arxiv.org/abs/#1}{arXiv:#1}}
\newcommand{\FF}{\mathsf F}
\newcommand{\Tr}{\operatorname{tr}}
\newcommand{\res}{\operatorname{res}}
\newcommand{\pr}{\operatorname{pr}}
\newcommand{\topic}[1]{\par\medskip\noindent\textbf{#1}\enspace\ignorespaces}
\title{Matrix universes, tensor-product operads\\ and relative spectra of units}
\author{Andrei V. Ershov}
\date{Revised research draft, 28 December 2026}
\begin{document}
\maketitle
\begin{abstract}
Finite matrix subalgebras of the universal UHF algebra form a
multiplicative analogue of finite subspaces of an inner product
universe. Using the operad of embeddings of tensor powers, we
identify a graded $E_\infty$ space of flags with a space of
localized complex $K$-theory lines with sections of prescribed
rank. Group completion gives a relative spectrum of units together
with a virtual degree. We compute its space of degree splittings
and distinguish two obstructions to coherent choices.

For all arities we compute the exact number of constant tensor
factors needed to trivialize an operation on a finite skeleton of
the classifying space of a symmetric group. At each prime dividing
the matrix size, a filtration estimate on iterated wreath products
is attained on a cyclic subgroup, where even divisibility by the
stabilized rank fails. We compute the additive order at all primes
and identify the optimal common annihilator of reduced complex
permutation bundles with the denominator of the Todd polynomial.
We give the real analogue and determine the exact real tensor
order for all odd matrix sizes. In each dimension one tensor
power attains both bounds. We also determine where the order
of the canonical bundle on a Euclidean configuration space
first acquires each odd prime power.

Complex linearization of finite sets recovers Adams's complex
$e$-invariant. We determine the least size realizing each
attainable value by permutations. Finally, a stabilization of
matrix-indexed diagrams gives local systems of spectra on the
flag space.
\end{abstract}
\begingroup\small
\makeatletter
\renewcommand{\l@section}{\@dottedtocline{1}{0em}{2em}}
\makeatother
\setcounter{tocdepth}{1}
\tableofcontents
\endgroup
\clearpage

\section{Introduction and results}

In an inner product universe a flag $V\subset W\subset Z$ has
successive complements whose orthogonal sum is the full complement.
For unital full matrix algebras $B\subset C\subset D$ the corresponding
identity is
\[
 (B'\cap C)\otimes(C'\cap D)\xrightarrow{\ \cong\ } B'\cap D .
\]
The map is multiplication. The natural dimension label now multiplies.
This suggests using flags of subalgebras to construct multiplicative
infinite loop spaces. There are two questions. Which spectrum does
this procedure produce? How much of the original tensor symmetry
can be recovered from it?

We work with complex matrices and unital star embeddings. Put
\[
 \U=\overline{\bigcup_{h\ge1}M_{h!}},\qquad
 A_l=M_{l^\infty},\qquad D_{m,l}=M_m\otimes A_l .
\]
The inclusions are standard amplifications. The universal UHF algebra
$\U$ contains every matrix size. For $l\ge2$ and $(m,l)=1$ let
$X_m=X_m(l)$ be the classifying space of the topological poset of
unital matrix subalgebras of $\U$ of sizes $ml^a$, $a\ge0$.
Inclusions are the only arrows. In particular its simplices are
actual flags. The space of subalgebras of one size $b$ alone is a
model for $B\PU(b)$.

Let $R_l=\KU[1/l]$, $\Lambda_l=\Z[1/l]$ and put
\[
 Y_l(m)=(\Omega^\infty R_l)_m,\quad
 U_l=\GL(R_l)_1,\quad g_l=\tau_{\ge1}\gl(R_l),\quad
 W_l=\Sigma g_l=\tau_{\ge2}\pic(R_l).
\]
Here the subscript on $\GL$ denotes the multiplicative identity
component, and $//$ denotes homotopy orbits. The last equality
denotes the standard equivalence from the definition of the Picard
spectrum. Thus $\Omega^\infty W_l=BU_l$.

\begin{thm}[Flags and rank sections]\label{introflags}
The operations induced by embeddings $\U^{\otimes r}\to\U$ give a
multiplicatively graded equivalence of $E_\infty$ spaces
\[
 \boxed{\displaystyle
 \coprod_{(m,l)=1} X_m
 \ \simeq\ \coprod_{(m,l)=1}B\Cat_{m,l}
 \ \simeq\ \coprod_{(m,l)=1}Y_l(m)//U_l .}
\]
Here $\Cat_{m,l}$ has the abstract matrix algebras of the indicated
sizes and all unital embeddings. For each grade one also has
$X_m\simeq B\Aut(D_{m,l})$. Tensor multiplication
$X_a\times X_b\to X_{ab}$ is an equivalence if $(a,b)=1$.
\end{thm}

The homotopy quotient classifies an oriented $R_l$-line with a
section of rank $m$. Orientation here means reduction to $U_l$.
In particular the last arrow in the theorem retains the tensor
symmetries of the sections. The assertion about $B\Aut$ is an
assertion about individual spaces. No arbitrary family of algebra
identifications is assumed to preserve all tensor operations.

Fix $k\ge2$ prime to $l$. Let $\mathbf M=\mathbf M_{k,l}$ denote
the connective spectrum obtained by group completing
$\Mon=\coprod_{n\ge0}X_{k^n}$. Its degree is the exponent $n$,
extended to virtual exponents. Use $v$ for the connective spectrum
of units of $R_{kl}$ restricted to the components $k^\Z$.
Restriction of components means pullback along the corresponding
subgroup on the zeroth Postnikov section.

\begin{thm}[Full group completion]\label{introfull}
There is a cofiber sequence
\[
 g_l\longrightarrow v\longrightarrow\mathbf M
      \xrightarrow{\,f\,} W_l .
\]
Here $f$ forgets the section. With
$T=\fib(W_l\to W_{kl})$ there is a splitting over virtual degree
\[
 \boxed{\mathbf M\simeq H\Z\oplus T.}
\]
Nevertheless, for any spectrum map $s:H\Z\to\mathbf M$ of nonzero
degree, $fs$ is nonzero and has infinite order.
\end{thm}

\paragraph{How many splittings?}
Theorems~\ref{sections} and \ref{rigid} answer this question.
After choosing the unique class with locally trivial forgetful
map at the primes of $k$, the classes are parametrized by
\[
              \prod_{p\mid k}(\Z_p^\times/\mu_{p-1}).
\]
Even a single odd prime gives uncountably many. All come uniquely
on components from the corresponding finite-set construction.
Nevertheless the matrix space of splittings has nonzero higher
homotopy in every positive even degree, whereas the finite-set
space is homotopy discrete. This comparison uses the strict
Picard calculation of Carmeli and the logarithm of Rezk.
The local normalization imposes no nullity at primes outside $kl$.

\begin{thm}[Finite-rank obstruction]\label{intropower}
There is no $E_\infty$ map from the discrete additive monoid $\N$
to $\Mon$ taking $1$ to positive degree. More precisely, take the
$p$-fold tensor operation on a point of $X_k$, restricted to cyclic
permutations and then to the lens space $L_p^{2d+1}\to BC_p$.
For $p\mid k$, put $s=v_p(k)$. After tensoring with $t$ additional
constant factors of size $k$, the resulting map to $X_{k^{p+t}}$
is nullhomotopic precisely when
\[
                         d+1\le (t+1)s(p-1).
\]
The universal operation on $BC_p$ becomes homotopic to a constant on passage to
group completion, although no finite number of stabilizations
makes it constant on all finite skeleta simultaneously.
\end{thm}

For example, the tensor square of a fixed copy of $M_2$ appears
constant if one ignores the interchange of the factors. Allowing
the interchange to vary over $\R P^{2d+1}$ produces a class
requiring exactly $d$ additional doublings, for odd $l$. Its
underlying line is trivial throughout. The obstruction to making
the \emph{stable splitting} respect the forgetful map comes instead
from primes $q$ outside $kl$. This explains why the mere existence
of representatives in every degree gives little information about
coherent representatives.

\paragraph{How large a stabilization is necessary?}
Given $r$ copies of the same matrix algebra, a permutation of the
copies acts on $V_{k,r}=(\C^k)^{\otimes r}$. Write
$e_{k,r}=[V_{k,r}]-k^r$ for the associated reduced class on
$B\Sigma_r$. Testing whether the operation becomes constant after
$t$ stabilizations means testing whether $k^t e_{k,r}$ is a
multiple of $k^{r+t}$ in reduced complex $K$-theory with $l$
inverted. The following result makes the test effective.

\begin{thm}[Cyclic detection for tensor permutations]\label{introdetect}
Fix $p\mid k$ and $w\ge0$. If $r\ge p$, the first dimension in
which $p^w e_{k,r}$ can be nonzero locally at $p$ is attained
by restriction to a cyclic subgroup generated by disjoint cycles
of equal $p$-power length, with the remaining letters fixed.
At that dimension the restriction to a suitable lens-space
skeleton also fails divisibility by $p^{w+rv_p(k)}$. If $r<p$
the class vanishes locally at $p$ on every finite skeleton.
For $r=p^a$ with $a\ge1$ the first dimension is
\[
             2(p-1)\bigl(v_p(k)p^{a-1}+\max(0,w-a+1)\bigr).
\]
\end{thm}

Theorem~\ref{firstdim} gives the minimum for all $r$.
Corollaries~\ref{order} and~\ref{round} give the exact order
on each finite skeleton and the least uniform stabilization
there. For instance the tensor fourth power of $\C^2$ has
reduced class of $2$-primary order four on the four-skeleton of $B\Sigma_4$.
An interchange of two slots sees zero, while a $4$-cycle detects
the whole obstruction at two. The proof uses all the nested blocks in
a Sylow subgroup to bound the filtration, even though a single
cyclic subgroup suffices to attain the bound. The optimal cycle
length can change with $w$ (Example~\ref{change72}).

A simpler formula results if all arities are allowed. The least
number of stabilizations sufficient in every arity up to dimension
$2d+1$ is
\[
           \max_{p\mid k}\left\lfloor
                     \frac{d}{v_p(k)(p-1)}\right\rfloor .
\]
This maximum is already attained in prime arity. We also compute
the order at the primes not dividing $k$, where a single
$p$-cycle suffices for every $r\ge p$ (Theorem~\ref{coprimeorder}).
Thus the class in the preceding example has integral order twelve
and requires two doublings. Finally, the denominator of the
degree-$d$ Todd polynomial is exactly the least positive integer
annihilating the reduced complex permutation bundles of all finite
coverings in the same dimension range. This integer can already
be realized by a single tensor permutation representation
(Corollary~\ref{uniformarity} and Proposition~\ref{permorder}).

For real permutation bundles in dimension $n$ the odd part is unchanged, and the
power of two is determined by the order of the real line on
$\R P^n$. The real and complex universal orders in dimension four
are $24$ and $12$. For odd $k\ge3$ and $r\ge2$ we compute the
$2$-primary order of the reduced real tensor permutation bundle
on the $n$-skeleton of $B\Sigma_r$. Write $\alpha(n)$ for the
number of positive integers at most $n$ congruent to $0,1,2,4$
modulo eight. The answer is
\[
               2^{\max(0,\alpha(n)+1-v_2(k-1))}.
\]
A single transposition detects this order. The upper bound
uses the gaps in the real Bott coefficient groups to control
successive tensor squares (Theorem~\ref{realodd}).
For each dimension a single tensor power attains both universal bounds (Corollary~\ref{bothorders}). For the
canonical bundle on configurations of $N$ points in $\R^m$ we
also determine when each odd prime power first occurs. For
$p\le N$ odd and $1\le j\le\lfloor(m-1)/2\rfloor$, the order
first becomes divisible by $p^j$ in dimension $2j(p-1)$
(Proposition~\ref{configorders}).

\paragraph{Two further results.}
Sections~\ref{sets}--\ref{adams} compare Cartesian products of
finite sets with matrix tensor products. On the positive homotopy
groups of the resulting relative spectra, complex linearization
in even degree $2j$ sends an element of the $(2j-1)$st stable stem
supported at primes of $k$ to its classical complex $e$-invariant.
Theorem~\ref{exactimage} gives the exact fixed-rank image. An
attainable fraction of order $n$ requires minimum size $n$, except
when $n$ is even and $j\equiv2\bmod4$, when it requires $2n$. For instance the image on
$\pi_4$ at matrix size eight has order four. The complex $J$-homomorphism gives
values of unbounded $p$-power order for every $p\mid k$
as the degree varies (Corollary~\ref{unbounded}).

Theorem~\ref{desuspend} answers a version of the original indexing
question. Using traceless Hermitian coordinates and their complement
Thom spaces gives a category of matrix-indexed spectra. If one
requires the suspended structure maps to be equivalences, one
recovers ordinary spectra when all sizes are allowed, but local
systems of spectra on $B\Aut(D_{m,l})$ when sizes are restricted
to $ml^a$. The universal line with its section is a distinguished
example. This describes what an ambient matrix universe contributes
once ordinary suspension is available. Corollary~\ref{based}
also gives a construction starting with pointed spaces.

\paragraph{Background and scope.}
The finite matrix Grassmannians of \cite{ErGrass} are earlier
instances of the geometry of subalgebras. Allowing a universal
ambient algebra removes coprimality conditions on the ambient
multiplicity. Keeping a prescribed set of sizes in the flags
retains the arithmetic restriction of interest.

The companion manuscript \cite{LAB} gives the matrix nerve theorem,
a classification of lax algebra bundles (LABs) on finite complexes,
and a relative Picard description of connected tensor group completion.
We rederive the space and spectrum comparisons here. The classification
of strict cover diagrams is only needed to interpret the answers
as LABs. The proofs below use flags, changes of unitary coordinates
and the multiplicative vector bundle model of $K$-theory. In
particular we give the comparison on symmetric operations, which
is essential for the tensor permutation calculations. We do not identify
the specific infinite loop comparison of \cite{DPunits} with our
graded flag zigzag. The unit spectra used below are defined directly
from localized complex $K$-theory.

The operadic approach follows May and Segal \cite{May,Segal}.
Dadarlat--Pennig use tensor powers and automorphism groups to
construct unit spectra \cite{DPunits}. Sagave studies graded units
for ring spectra \cite{Sagave}, with grading related to periodicity.
Our grading records matrix size. The multiplicative localization
of finite sets has classical precedents, in particular the work
of Tornehave in \cite[Chapter VII]{May}. Arone--Barnea--Schlank
\cite{ABS} study stabilization of noncommutative spaces by means of
matrix algebras. Here stabilization varies the size of a unital
matrix factor. Ordinary spectra suffice for the resulting group
completion. Section~\ref{coordinates} explains why a direct
replacement of orthogonal suspension coordinates presents a
different problem.

\paragraph{Relation to earlier calculations in complex $K$-theory.}
The filtration of representation rings by restrictions to
skeleta goes back to Atiyah \cite{AtiyahChar}. His theory of
power operations supplies the tensor-power construction, its
filtration estimate and the order of the reduced regular
representation on prime lens spaces \cite{Atiyah}. In the
Burnside ring the word set $[k]^r$ is the total power of a
$k$-element set, with trivial input group. For the image and
characters of these operations see Cornelius and collaborators
\cite{CDM}. Complex linearization gives $V_{k,r}$. The
permutation comparison of \cite[Section 18]{LAB} provides
related geometric context.

On prime-power cycles our proof uses the Euler-character
calculation of Balderrama--Hou--Zhang \cite[Example 4.1.8]{BHZ}
and an elementary form of the lens-space order calculation of
Yanagida \cite{Yanagida}. In particular, we regard the cyclic
order formula as an application of earlier calculations.
Gilkey's detection theorem \cite[Theorem 4.1]{Gilkey} concerns
groups acting freely and linearly on spheres. It does not apply
directly to $\Sigma_r$ for $r\ge4$, since restriction to a Klein
four group would give a sum of characters, each having a
nontrivial kernel. K{\i}rdar \cite{Kirdar} studies the four-skeleton
of $B\Sigma_4$ for the standard representation, a different
class from the tensor permutation class considered here. We give
a separate check of the order for the standard class in
Remark~\ref{standardfour}, distinguishing its real and complex forms.

For ordinary permutation bundles our proof uses towers of
finite coverings and the prime cyclic calculation. The real
$2$-primary formula is also implicit in the work of Cohen, Cohen,
Kuhn and Neisendorfer on configuration spaces \cite{CCKN} and
Adams's theorem on real projective space \cite{AdamsVF}.
Section~\ref{confcomparison} gives the deduction. It also
separates the known order on the whole configuration space
from the finer question about its skeleta. The latter uses the
finite equivariant models of Blagojevi\'c and Ziegler \cite{BlZ}.
For tensor powers in odd size the transposition lower bound is
elementary. The additional point of Theorem~\ref{realodd} is the
matching upper bound, including the drop in order when the
coefficient of the transposition is even. The universal bound
on real permutation bundles alone does not give that drop.

The issue addressed in Section~\ref{arbitrary} is whether
the cyclic tests give the exact answer for the full symmetric
group at the \emph{same finite dimension}. The main step is the
estimate for a multiple of the reduced tensor class on an iterated
wreath product, with the shift determined by its depth. The
calculation then handles all the blocks simultaneously and
excludes divisibility by the stabilized rank on a smallest test
complex. We know of no earlier statement of this combination of
results. The claims about detection concern the specified classes and
do not assert injectivity on the full $K$-group.

\paragraph{Conventions.}
Use compactly generated spaces, point-norm topology on homomorphisms,
and homotopy-invariant classifying spaces, for example the realization
of the diagonal of the levelwise singular nerve. We freely use
equivalent iterated realizations. Simplicial equivalences below are
taken levelwise before realization unless specified. Products,
orbits written $//$, colimits of homotopy types, and mapping spaces
of structured objects are derived. Ordinary realization of the
abstract matrix nerve gives the same weak type, since degeneracies
insert a point in a compact Lie homogeneous manifold on each size
component and are cofibrations. We write $\cmt$ for commutative
monoids in spaces, equivalently $E_\infty$ spaces. Grouplike objects
correspond to connective spectra \cite{May,Segal,HA}. We distinguish
a spectrum from its zeroth space. We use the infinity category of spectra for coherent constructions
and its homotopy category for exact triangles and groups of maps.
When applying a topological operad to a derived nerve we also take
singular simplices of the operad. This respects products and gives
the claimed actions on the diagonal model. We call a map constant
in homotopy statements if it is homotopic to a constant in the
specified component. By $b$-connective we mean vanishing below $b$.

\section{The universe and its operad}

Write $\Emb$ for unital star embeddings. A matrix universe for
a set of primes $P$ can more generally be taken to be the UHF
algebra with supernatural number $\prod_{p\in P}p^\infty$.
We use $\U$ for the universal choice. The algebraic union in its
definition has countable vector-space dimension. The completion
is separable. It is the completion to which the contractibility
results apply.

\begin{prop}\label{op}
The spaces
\[
 \Op(r)=\Emb(\U^{\otimes r},\U)
\]
form an $E_\infty$ operad under substitution and permutation of tensor
factors. Also $\Emb(M_b,\U)$ is weakly contractible for every $b$.
\end{prop}
\begin{proof}
Use the standard associativity identifications of tensor products.
Substitution is continuous by approximation on elementary tensors
and contractivity. The nullary space is the unit inclusion. For
$r>0$, $\U^{\otimes r}\cong\U$, and simplicity identifies the space
with the unital endomorphism space after choosing such an isomorphism.
Dadarlat--Pennig \cite[Theorem 2.3]{DP} prove contractibility of
this space and of $\Aut(\U)$. Injectivity makes the permutation
action free. Equivalently one may use a singular operad and a
cofibrant replacement throughout.

For the second assertion all unital copies with specified frames
are conjugate by unitaries. Indeed their minimal projections are
equivalent by the trace classification of projections in a UHF
algebra, and an equivalence of first projections extends using matrix
units. The restriction map from $\Aut(\U)$ has local sections.
For nearby frames $e,f$, the polar unitary of
$\sum_i f_{i1}e_{1i}$ intertwines them and varies continuously.
The stabilizer is the automorphism group of the commutant,
another copy of $\U$, since the standard copy splits off as a
tensor factor. Apply the same contractibility theorem to this
locally trivial bundle.
\end{proof}

Give $\Gr_b(\U)$ the quotient topology from frames, and each space
of flags the incidence subspace topology in the product of these
Grassmannians. The frame projection is a principal $\PU(b)$-bundle.
For instance embed the frame space in the finite product of copies
of $\U$ by matrix units. Equivariant coordinates near an orbit can
be obtained by projecting onto the fixed matrix algebra by a
conditional expectation. The resulting linear map on $M_b$ is
near the compact submanifold of automorphisms for frames near that
orbit. A tubular retraction for a right-invariant Euclidean metric
gives an equivariant map to $\PU(b)$, hence local sections.
Thus
\[
                        \Gr_b(\U)\simeq B\PU(b).
\]
A flag is determined locally by a frame of the largest algebra and
a flag in that finite matrix algebra. These descriptions agree with
the indicated topologies, since coordinates of an element in
varying matrix units are continuous (use the normalized trace).

For $h\in\Op(r)$ and subalgebras $B_i$, put
\[
                    h_*(B_1,\ldots,B_r)=h(B_1\otimes\cdots\otimes B_r).
\]
This is continuous using local frames and preserves inclusions in
each variable. It therefore acts on simultaneous flags. Sizes
multiply, so this is an operad action on the disjoint union graded
by $m$. A single fixed $X_m$ need not be closed under it.
The scalar algebra is the unit. Taking the poset of all sizes
with \emph{all} inclusions would lose the information, since it
has an initial object. We retain inclusions only within each
specified grade.

Everything in Proposition~\ref{op} works in the smaller universe
above for sizes supported on $P$, provided $P$ is nonempty.
In particular one may use $M_{(kl)^\infty}$ throughout the
single-generator construction. The smaller algebra $D_{k,l}$
plays a different role because the exponent of a prime of $k$
in its supernatural number is finite.

\section{Framed flags, finite approximations and the UHF group}

\subsection{Remembering the order of tensor factors}

For an ambient algebra $D$ use $\Pos_m(D)$ for the indicated poset
of sizes $ml^a$, and $\Fr_m(D)$ for its framed version. An object
of the latter is $\varphi:M_b\to D$. There is one arrow precisely
when the ranges are nested in the specified direction. Both the
source and target frames are part of an arrow. There are functors
\[
 \Pos_m(D)\ \xleftarrow{\ u\ }\ \Fr_m(D)
                     \ \xrightarrow{\ v_0\ }\ \Cat_{m,l}.
\]
The right functor reads an inclusion in the two coordinates. The
space of framed $j$-simplices with dimensions $b_0,\ldots,b_j$ is
homeomorphic to
\begin{equation}\label{frames}
 \Emb(M_{b_j},D)\times
       \prod_{i=1}^j\Emb(M_{b_{i-1}},M_{b_i}).
\end{equation}
Reconstruct the frames from the final one by composition.

\begin{lem}\label{change}
For $D=\U,D_{m,l}$ or a finite matrix algebra, $Bu$ is an equivalence.
For $D=\U$, so is $Bv_0$.
\end{lem}
\begin{proof}
The last claim follows from \eqref{frames}. For the first, put
$q+1$ independent frames on each vertex and use the same arrow
rule. Varying $q$ gives a simplicial category over the poset.
At fixed flag length this is the Čech resolution of the space
of flags by choices of frames. It realizes to that space by local
sections and numerability (the spaces are metrizable). In the
other direction the constant simplicial category with one frame
maps in by repeating it. At each $q$ projection to the first frame
is inverse up to a continuous natural isomorphism, since two
framings of one range have unique comparison arrows. Realize in
both directions. This also proves the assertion for repeated
vertices and empty size strata.
\end{proof}

We need more than the space equivalence. Use the categorical
Barratt--Eccles operad $\E$, whose $r$th category is the chaotic
groupoid of the orders of $r$ letters. We also write $\E$ for its
nerve or classifying operad. Fix lexicographic bases so tensor
products are strictly associative. The abstract categories are
permutative under tensor product across grades. Their $\E$-action
uses ordered products and the canonical block shuffles.

\begin{prop}\label{framedoperad}
For $D=\U$ the preceding zigzag is a zigzag of equivalences in
graded commutative monoids in spaces.
\end{prop}
\begin{proof}
Use the product operad $\Op\times\E$ on framed objects, treating
$\Op$ as categories with only identity arrows. Given $(h,\sigma)$
take the frames in the order $\sigma$, reorder the actual ambient
tensor factors back to input order and apply $h$. In particular
the range is independent of $\sigma$. An arrow changing the order
or increasing ranges is sent to the unique inclusion arrow of
framed ranges. Substitution holds on objects by the permutation
identities for tensor products and on arrows by uniqueness.
Continuity follows from \eqref{frames}. Under $u$ this operation
forgets the order. Under $v_0$ it forgets $h$ and reads ordered
tensor products and conjugation by precisely the intervening
shuffle matrices. This last assertion follows by writing a pure
tensor in the two frames. Both projections of operads are aritywise
equivalences between $E_\infty$ operads. Lemma~\ref{change} now
gives the assertion. In particular the comparison controls loops
arising from permuting repeated equal factors.
\end{proof}

\subsection{Finite flags suffice}
There is a useful way to draw this classifying space entirely
with compact manifolds. The map
\begin{equation}\label{fin}
 \Tel_h B\Pos_m(M_{h!})\longrightarrow X_m
\end{equation}
is a weak equivalence. In fact each nonempty fixed size stratum of
flags is a homogeneous space of $U(h!)$ by simultaneous adaptation
of the tensor bases. Use Lemma~\ref{change} and \eqref{frames}.
It suffices to see that the telescope of $\Emb(M_b,M_{h!})$ is
weakly contractible. Once $b\mid h!$ this is the quotient
$U(h!)/(1_b\otimes U(h!/b))$. In any fixed positive degree,
eventually both unitary groups are in the stable range. On odd
homotopy groups the inclusion multiplies by $b$, by block sum.
Bott periodicity \cite{Bott} and the exact sequence leave $\Z/b$ in odd
degrees of the quotient and zero in even degrees. The transition
multiplies by $h+1$ in the odd groups. All elements eventually
die, and the spaces are connected. Telescopes commute with
realization, giving \eqref{fin}. Thus maps from finite complexes
and comparisons of finitely many such maps occur at finite stages.
The stage can depend on the data. We do not require the entire
operad to preserve any one finite stage.

\subsection{The ambient algebra of the prescribed type}

\begin{prop}\label{ambient}
For $D=D_{m,l}$, $B\Pos_m(D)$ is weakly contractible, and the
homotopy quotient by $G=\Aut(D)$ fits into equivalences
\[
 BG\ \longleftarrow\ (B\Pos_m(D))//G\
        \longleftarrow\ (B\Fr_m(D))//G\
        \longrightarrow B\Cat_{m,l}.
\]
\end{prop}
\begin{proof}
Write $D_N=M_{ml^N}$. First, for fixed $b=ml^a$ the map
\[
       \Tel_N\Emb(M_b,D_N)\longrightarrow\Emb(M_b,D)
\]
is a weak equivalence. Here is the relative approximation argument.
Trace expectations onto $D_N$ approximate the identity uniformly
on compact sets. Apply them to a compact family of matrix units.
Correct nearby units continuously, fixing exact ones. Explicitly
take the spectral projection near one of the approximate first
diagonal entry, say $e$, and form the row $w$ with entries
$a_{i1}e$ using the approximated first column. Then $w^*w$ is
invertible in the corner with unit $\operatorname{diag}(e,\ldots,e)$,
and $ww^*$ is close to one. The rectangular polar part $v$ satisfies
$v^*v=\operatorname{diag}(e,\ldots,e)$ and $vv^*=1$.
The entries $v_i v_j^*$ are exact units. All estimates are uniform
for fixed $b$ by continuity of these formulas near exact systems
(or the elementary product norm inequalities and the spectral gap).
The polar intertwiner from Proposition~\ref{op} is close to one,
so its logarithm gives a homotopy. Families already in a fixed
earlier stage on a closed subset are unchanged there. Apply to
spheres and disks.

By \eqref{frames} this approximation gives $B\Fr_m(D)$ as the
telescope of the finite ambient versions. Each has a terminal
object, the identity frame of $D_N$. Lemma~\ref{change} proves
the first assertion. It also gives the middle equivalence after
taking homotopy orbits. Finally $G$ acts transitively on the final
frames in \eqref{frames}, again by the trace and matrix units.
The stabilizer is $\Aut(A_l)$, contractible by \cite{DP}, and
the orbit map has local sections. Hence taking $G$-homotopy orbits
and projecting to the abstract string is an equivalence at every
level. This proves the last assertion.
\end{proof}

The contrast between the two ambient algebras explains the nerve
theorem geometrically. In $D_{m,l}$ the entire flag space is
contractible, and its homotopy quotient records changes of ambient
coordinates. In $\U$ the space of final frames is already weakly
contractible, and the flags themselves give the classifying space.
Together with the strict classification of \cite{LAB}, maps from
a finite CW complex into these universal flags classify LABs of
the indicated type modulo the morphisms, refinements and concordances
there. Neither the next comparison nor its applications require
that strictification theorem.

\section{A symmetric bar of unitary groups}\label{bar}

Let $\mathcal V$ be the unitary groupoid on standard positive
dimensional complex spaces, with tensor product. Use the following
subspaces of its classifying space, with their commutative monoid
structures from the symmetry:
\[
 P=\coprod_{a\ge0} BU(l^a),\qquad
 \mathcal V_m=\coprod_{a\ge0} BU(ml^a),\qquad M=\coprod_{(m,l)=1}\mathcal V_m .
\]
Here $P$ and $M$ are monoids, $\mathcal V_m$ is a $P$-space and $\mathcal V_1=P$.
We use $B(M,P,*)$ for the two-sided bar. Its simplicial terms
$M\times P^j$ and structure maps live in $\cmt$. Their realization
is the pushout $M\amalg_P *$ there. Indeed finite products are
also coproducts in commutative monoids (a pair of maps extends by
addition), and the bar computes the relative coproduct. Equivalently
apply the mapping-space criterion to its simplicial coproducts.
Realizations are computed on underlying spaces since finite products
commute with sifted colimits. One can also use the explicit bar
throughout.

\begin{thm}\label{unitbar}
There is an equivalence in graded $\cmt$
\[
                  B(M,P,*)\simeq\coprod_m B\Cat_{m,l}.
\]
The map from $BU(b)$ in bar degree zero corresponds to
$BU(b)\to B\PU(b)\to B\Cat_{m,l}$ for $b=ml^a$.
\end{thm}
\begin{proof}
Write $\Cat$ for the disjoint union of the abstract categories.
Use the following simplicial groupoid $\mathcal D_j$.
An object is a string of $j$ arrows in $\Cat$. A morphism changes
coordinates at its $j+1$ vertices by actual unitaries, so the
squares commute after the vertical arrows act by conjugation.
Scalars are retained. Horizontal faces compose or omit arrows.
Tensoring at all vertices gives a symmetric monoidal structure,
and the horizontal operators preserve it.

\emph{From the bar to the grid.}
At level $j$, send $(H,T_1,\ldots,T_j)$ to the standard string
with $i$th space $H\otimes T_1\otimes\cdots\otimes T_i$.
Send $(u,b_1,\ldots,b_j)$ to the corresponding prefix products
of unitaries. This commutes with the horizontal operators. The
first face merges $H,T_1$, interior faces merge adjacent $T$'s,
and the last drops $T_j$. Inserting a unit uses the specified
unit object, with identity morphism.

These functors are strong symmetric monoidal. The constraint at
vertex $i$ shuffles the two prefix words into pairs in order,
including the pair of initial letters. Conjugation by consecutive
shuffles gives a commuting square with the standard inclusions.
For a merged pair of columns the shuffle is exactly the composite
of the shorter prefix shuffle and the interchange in the tensor
functor on that pair. Omitting a column or inserting a unit gives
the corresponding shortened word. The associativity, symmetry
and all simplicial compatibility diagrams commute since both
routes give the identical permutation of the labelled factors.
This verifies a simplicial comparison in commutative monoids.
For precision, implement this step with the Segal construction
\cite{Segal}. For a finite pointed set take a system of objects
indexed by subsets of its nonbasepoint letters, with the unit on
the empty set and coherent tensor identifications on disjoint
unions. Arrows are compatible families of isomorphisms. Inverse
image on subsets gives the structure functors. Restriction to
singletons is an equivalence to the corresponding product groupoid:
take ordered tensors for a continuous inverse up to the canonical
natural isomorphism supplied by the identifications. A normal
strong symmetric monoidal functor acts on the systems by composing
with its tensor constraints. This respects composition of such
functors. The horizontal identities including their constraints
hold by the labelled permutation check above. At one letter
this recovers the ordinary simplicial comparison. The merge of
columns models multiplication in commutative spaces, since it
is symmetric monoidal and restricts to the identity on each of
the two coproduct inclusions. This gives the bar diagram with
its coherent merges (iterated merges have the same restrictions
and the shuffles compose).

For fixed sizes the product of the vertex unitary groups acts
transitively on strings: standardize the arrows in succession.
A stabilizer at the standard string consists exactly of the
prefix products above. Given the preceding unitary, the next one
is determined up to a unique unitary on the new multiplicity
space. Even a multiplicity of one contributes $U(1)$.
The inclusion of this stabilizer induces an equivalence onto the
classifying space of the action groupoid, since the orbit is a
Lie homogeneous space. This proves a level equivalence.

\emph{From the grid to the matrix nerve.}
Take the nerve vertically. On the diagonal send a square grid
to its diagonal string, using conjugations on vertical edges.
Each diagonal step can follow either of the two paths by
commutativity. This gives a simplicial map to $N\Cat$.

Here it is important to check the symmetry action. On a diagonal
$j$-simplex an element of the Barratt--Eccles nerve consists of
orders $\sigma_0,\ldots,\sigma_j$. The action from the vertical
nerves takes tensor products in order $\sigma_i$ in row $i$
and inserts the change-of-order unitary on each vertical step.
Reading the diagonal gives the product of the diagonal arrows
with the same reorderings, now acting by conjugation. This is
precisely the nerve action on the permutative category $\Cat$.
Hence the diagonal comparison respects the $E_\infty$ structure.
This check avoids identifying unrelated symmetries on the two
directions of a grid.

One way to make the passage between the two usual models of
commutative spaces explicit is to use the natural map
$\E(r)\times\mathcal A^r\to\mathcal A$ of categories for a
permutative category $\mathcal A$. A strong symmetric monoidal
functor intertwines these maps by the iterated tensor constraints,
natural also in changes of order by symmetry. For a tree of
operations the iterated constraints along any contraction agree
by monoidal coherence. Taking nerves gives the corresponding
coherent map of operad algebras (an isomorphism gives a path, and
a composable string gives the whole simplex). This is the same
structure obtained by recording tensor products over the fibers
of maps of finite pointed sets in the Segal construction. In the
grid comparison all these constraints are the labelled shuffles
described above. Thus we only need strict equivariance for diagonal
reading, where it holds on the nose.

For the underlying equivalence insert identity vertical changes.
At fixed vertical degree $q$ the horizontal category has objects
columns of $q$ changes and arrows commuting horizontal strips.
Projection to the first row is inverse to insertion up to natural
isomorphism. Its components from a repeated first row to the given
column are the successive composite changes acting by conjugation.
They are continuous. Hence insertion is an equivalence on realization.
Diagonal reading is its left inverse. Diagonal and iterated realization
agree up to natural equivalence, compatibly with products. These
arguments may all be applied after singularization. For a zero-length
horizontal string repeat it by horizontal degeneracies before
taking the diagonal. The map then reads changes by conjugation, proving
the last claim.
\end{proof}

Discarding the scalar arrows at the beginning would obscure the
unitary bar. In particular the map out of $BU(b)$ describes the
algebra bundle $\End(V)$ of a vector bundle $V$. This observation
will identify the geometric tensor operations without a choice of
lift from projective to unitary automorphisms.

\section{Localizing the size and retaining the section}\label{rank}

The vector bundle class map
$\coprod_b BU(b)\to\Omega^\infty R_l$ respects tensor products
as an $E_\infty$ map. We recall the input here. Adjoin dimension
zero, use orthogonal sum for additive group completion and tensor
for its distributive multiplication. This is the bipermutative
model for $\ku$, with zeroth space $\Z\times BU$. The class map
is multiplicative by the multiplicative infinite loop space
construction \cite{May,GMMO}. Equivalently take this model for
connective complex $K$-theory, then invert Bott and $l$. In
particular on automorphisms of a tensor word the symmetry is the
actual unitary permutation of its factors. This much structure
would not follow just from the ordinary ring of vector bundle
classes.

Put
\[
 D=\coprod_{z\in\Z}Y_l(l^z),\qquad
 H_m=\coprod_{z\in\Z}Y_l(ml^z),\qquad H=\coprod_m H_m .
\]
The following two maps are in graded commutative monoids:
\begin{equation}\label{normalized}
 B(M,P,*)\longrightarrow B(H,D,*)
       \longleftarrow B\left(\coprod_m Y_l(m),U_l,*\right).
\end{equation}
The left arrow uses vector bundles, and the right includes normalized
ranks. In particular we do not posit a coherent section of a
discrete degree map by scalar units.

\begin{lem}\label{localize}
Both arrows of \eqref{normalized} are equivalences.
\end{lem}
\begin{proof}
The right arrow follows by induction of actions. Multiplication
gives $Y_l(m)\times^h_{U_l}D\to H_m$, an equivalence since
$D/U_l$ in the homotopy sense is discrete up to equivalence,
with representatives of ranks $l^z$, and each representative
acts by an equivalence. Take $D$-orbits.

For the first arrow telescope $\mathcal V_m$ by left multiplication by
the constant $l$-space. This is a diagram of right $P$-spaces,
using the associative structure. Its map to the corresponding
telescope of $H_m$ is an underlying equivalence. Indeed the
components of the first telescope have labels $ml^z$, with $z$
equal to the exponent at a stage minus the stage number. In a
fixed component and in any fixed positive homotopy degree the
unitary groups eventually reach the stable range. Tensor with
the trivial $l$-space acts additively by $l$ on bundle classes.
Thus the class map on telescopes identifies the even positive
groups with $\Lambda_l$ and the odd groups with zero, by Bott
periodicity. On the target every transition is already an
equivalence, including its permutation of components.
Here the stage number starts at zero. On a fixed component the
comparison with the target divides the class at stage $h$ by $l^h$
when expressed at stage zero. This is only a calculation on groups.
The same proof applies to $P=\mathcal V_1$ and $D=H_1$.

To identify $P^{\gp}\to D$, the homological group completion
theorem \cite{MS,Nik} identifies the homology of the telescope
of $P$ with that of $P^{\gp}$. Here powers of $l$ are cofinal
on components. The telescope comparison is induced, up to the
translations to the appropriate components, by the group
completion map followed by $P^{\gp}\to D$. We obtain a homology
equivalence and an isomorphism on components. The target components
are simply connected, and those of the grouplike source have
abelian fundamental group, hence are also simply connected by
$H_1$. Whitehead gives the equivalence. In particular $BP\to BD$
is an equivalence. This last statement also follows by looping
the bar definition of group completion.

Telescope inside $B(M,P,*)$ now leaves its homotopy type unchanged.
Indeed the map at each step is translation by the image of the
constant $l$-space in the commutative bar: multiply on the first
factor and use the unit on the others. This point is joined to
the unit by the bar one-simplex for the same element of $P$.
This homotopy stays in each grade. Since the bar commutes with
telescopes of the first variable, the telescope comparison above
(taken in right $P$-spaces, using the inverse of the stage-zero
equivalence on the localized side) proves $B(M,P,*)\simeq B(H,P,*)$ by the class map. Finally
$B(H,P,*)\to B(H,D,*)$ is an equivalence since the action factors
through $D$ and $BP\to BD$ is an equivalence. Explicitly the
action diagrams take every arrow to an equivalence, so factor
through the classifying spaces, with the same homotopy colimits.
\end{proof}

This proves the graded comparison in Theorem~\ref{introflags}.
The bar projection to $BU_l$ classifies the oriented line. In
our convention transport by $u$ sends a coordinate $x$ to $ux$.
The bar provides a section of its degree-$m$ part. Conversely,
pulling back the universal associated bundle identifies maps into
the total space with such pairs up to equivalence. On a connected
finite complex $S$, when the line has been trivialized, two sections
$x,y\in R_l^0(S)$ of rank $m$ give the same pair exactly when
\begin{equation}\label{orbit}
                x=uy,\qquad u\in R_l^0(S),\quad \operatorname{rank}u=1 .
\end{equation}
Indeed changes of trivialization are maps to $U_l$ and the reduced
ideal is nilpotent by skeletal filtration. This is the usual orbit
description of the fiber over the trivial bundle. The same
description works for arbitrary CW bases using actual unit-valued
maps. For a vector bundle of rank $b=ml^a$, Theorem~\ref{unitbar}
and \eqref{normalized} send $\End(V)$ to a trivial line with section
$l^{-a}[V]$. The normalization uses transport by an element in
the component of $l^{-a}$, a connected space. It specifies the
class of this individual family. All simultaneous tensor coherences
are supplied by \eqref{normalized}.

\begin{prop}\label{crt}
For $j\ge1$ we have
\[
 \pi_{2j}X_m=\Lambda_l/m\Lambda_l,\qquad
 \pi_{2j-1}X_m=0 .
\]
Multiplication $X_a\times X_b\to X_{ab}$ induces
$(u,v)\mapsto bu+av$ on these even groups. In particular it is
an equivalence for coprime $a,b$ and fails to be one for noncoprime
$a,b$.
\end{prop}
\begin{proof}
Use the fibration $Y_l(m)\to X_m\to BU_l$ in the rank model.
The loop action at the constant section is $u\mapsto mu$ from
$U_l$ to $Y_l(m)$. After additive translation to zero it induces
multiplication by $m$ on positive homotopy groups. The exact
sequence gives the displayed groups including simple connectivity.
All even classes come from the fiber. Over a sphere the reduced
ideal has square zero. Multiplying ranks plus reduced classes
gives the formula, which is an isomorphism precisely in the
coprime case by the Chinese remainder theorem.
\end{proof}

For a finite set $P_0$ of primes outside $l$, let the grade run
over integers supported there. Multiplication induces an equivalence
in $\cmt$
\[
 \prod_{p\in P_0}\left(\coprod_{a\ge0}X_{p^a}\right)
 \xrightarrow{\ \simeq\ }
 \coprod_{\operatorname{supp}(m)\subseteq P_0}X_m .
\]
Indeed the inclusions induce the map from the coproduct, which is
the finite product in $\cmt$, and the proposition checks each
component. For arbitrary prime sets take filtered colimits over
finite subsets, giving a restricted product. The multiplications
also commute with forgetting the section (tensor the lines).
For example a class of type $(6,5)$ has unique factors up to
equivalence of types $(2,5)$ and $(3,5)$ on every finite complex.
The assertion holds for spaces of families, not just classes.

\section{The entire spectrum and virtual degree}\label{stable}

Restrict to grades $m=k^n$. In this section write $R'=R_{kl}$,
$\Lambda'=\Lambda_{kl}$, $g'=g_{kl}$ and $W'=W_{kl}$.
The spectrum $v$ in Theorem~\ref{introfull} fits into
\begin{equation}\label{vtriangle}
 g'\longrightarrow v\xrightarrow{\deg}H\Z
             \xrightarrow{\partial}\Sigma g',
\end{equation}
since the allowed ranks are $k^\Z$. The degree of $k^n$ is $n$.
In particular $v$ retains the symmetries of multiplication of
these scalars. Assuming a splitting of \eqref{vtriangle} would
give a false shortcut.

\begin{lem}
The group completion of $Y=\coprod_{n\ge0}Y_l(k^n)$ is
$\Omega^\infty v$, via coefficient extension. The group completion
of the normalized bar is the zeroth space of
\[
                   \mathbf M\simeq \cof(g_l\longrightarrow v).
\]
The forgetful map is the cofiber boundary, with sign chosen by
the bar projection.
\end{lem}
\begin{proof}
The telescope of $Y$ by multiplication by the constant $k$ maps
by comparison to the telescope of the indicated components of
$\GL(R')$. Both have components indexed by $\Z$. As in
Lemma~\ref{localize}, on positive homotopy groups the telescope
inverts $k$, giving precisely $\pi_{>0}R'$. The homological group
completion theorem and the same simple connectivity argument
identify the group completion. The comparison map itself is
multiplicative. Group completion is a left adjoint and carries
the bar pushout to the pushout of connective spectra. Its cofiber
is connective. Projecting the bar to $B(*,U_l,*)$ is induced by
collapsing $Y$ to a point. The resulting map of pushouts is the
cofiber boundary, with the stated convention.
\end{proof}

Apply the cofiber sequence of a composite to $g_l\to g'\to v$.
This gives the triangle and identification
\begin{equation}\label{degtri}
 T\longrightarrow\mathbf M\xrightarrow{d} H\Z
       \longrightarrow\Sigma T,\qquad
 T=\cof(g_l\to g')=\fib(W_l\to W').
\end{equation}
The restriction of $f$ to $T$ is the fiber projection with compatible
sign. In the flag model this sends a pair to its oriented twist.
Let $P_k$ be the primes dividing $k$. On positive homotopy groups
$g_l\to g'$ simply localizes at $k$, so $T$ is connected with
\[
 \pi_{2j}T=\Lambda'/\Lambda_l\cong\Z[1/k]/\Z,\qquad
 \pi_{2j-1}T=0\qquad (j\ge1).
\]
The isomorphism is induced by inclusion since $(k,l)=1$.
In particular $T$ is supported at $P_k$. If $W=\Sigma\tau_{\ge1}
\gl(\KU)$, then naturally
\[
 T\simeq\fib(W\to W[1/k])
   \simeq \bigoplus_{p\mid k}\fib(W\to W[1/p]).
\]
Indeed $W_l\simeq W[1/l]$ by homotopy groups. The maps on fibers
from the single-prime localizations, followed by the change to
$l$, give the isomorphism on each primary group. This proves
the formula at spectrum level.

\begin{thm}[Splitting of virtual degree]\label{split}
The map $d$ in \eqref{degtri} admits a spectrum section.
Consequently $\mathbf M\simeq H\Z\oplus T$ over $H\Z$.
\end{thm}
\begin{proof}
The last map of \eqref{degtri} is, up to sign, the composite
\[
 H\Z\xrightarrow{\partial}\Sigma g'\longrightarrow\Sigma T .
\]
Localize at $P_k$, that is, invert primes \emph{outside} $P_k$.
This leaves the target unchanged. But $g'$ already inverts all
primes in $P_k$ on its homotopy groups. Thus the intervening
spectrum becomes rational. Any map from $H\Z$ to this localized
$\Sigma g'$ is zero: it factors through $H\Q$, and rational
spectra are graded rational vector spaces with degree-zero maps
on homotopy in the homotopy category. The intervening spectrum
has zero $\pi_0$. Hence the connecting map vanishes. Exactness
after mapping out of $H\Z$ gives the section.
\end{proof}

The proof kills the composite of $\partial$ with the quotient
map. Section~\ref{away} will show that $\partial$ itself has
infinite order. The ambiguity of this splitting is computed in Theorem~\ref{sections}.

\begin{cor}[All admissible grades]
Let $P_0$ be any set of primes not dividing $l$. The group
completion spectrum with all grades supported on $P_0$ is
equivalent to
\[
 H\!\left(\bigoplus_{p\in P_0}\Z\right)
 \ \oplus\ \bigoplus_{p\in P_0}\fib(W\to W[1/p]).
\]
\end{cor}
\begin{proof}
Use the graded product decomposition following Proposition~\ref{crt},
the splitting for $k=p$, and preservation of coproducts by group
completion. The sums for infinite $P_0$ are spectrum coproducts.
\end{proof}

\subsection{The finite stages inside the connected spectrum}

Translate grade $n$ by the inverse of the chosen constant point of
grade $n$ after group completion. The result in the connected
component is a twist with a relative trivialization. In coordinates
it sends a section $x$ of rank $k^n$ to $x/k^n$ over $R'$.
Indeed the action of $U_l$ on $U_{kl}$ after extension gives
\[
 \Omega^\infty T\simeq U_{kl}//U_l .
\]
The cofiber description uses the same quotient with all components
$k^\Z$ before translation. In particular on $\pi_{2j}$ the map is
\[
 \Lambda_l/k^n\Lambda_l\longrightarrow\Lambda'/\Lambda_l,
                  \qquad a\longmapsto a/k^n .
\]
It identifies the image with the subgroup killed by $k^n$. Hence
\[
 \Tel\bigl(X_1\longrightarrow X_k\longrightarrow X_{k^2}
                  \longrightarrow\cdots\bigr)\simeq\Omega^\infty T
\]
where the arrows tensor with a constant size-$k$ factor. Indeed
successive translations give compatible maps (choose successive
products of one inverse), and the formula proves the isomorphism
on homotopy groups. This telescope is a space description. The
spectrum comparison above was made before any such choices.

On a connected finite complex $S$ the exact sequence of the fiber is
\[
 0\to W_l^{-1}(S)\otimes(\Z[1/k]/\Z)
 \to T^0(S)\longrightarrow W_l^0(S)[k^\infty]\to0 .
\]
Here $[k^\infty]$ denotes elements killed by some power of $k$.
Indeed localization of coefficients commutes with cohomology on
finite complexes. The right term consists of primary components
of orientable Brauer twists in the sense of \cite{DPBrauer,DPunits}.
The kernel describes choices of relative trivialization. The
virtual degree splitting addresses a different exact sequence.

\section{What a permutation of equal factors remembers}\label{operations}

If $Z$ is an $E_\infty$ space and $z\in Z$, evaluation of the
$r$-ary operation on $r$ copies of $z$ gives
\[
                   P_r(z):B\Sigma_r\longrightarrow Z .
\]
Equivalently it is the restriction of the map from the free
commutative space $\coprod_r B\Sigma_r$ determined by $z$.
Its homotopy class depends only on the component of $z$. It is
constant in a discrete commutative monoid. In a grouplike space,
$P_r$ converts products of points to pointwise products of maps,
by naturality under multiplication.

Take $z$ to be a fixed $M_k\subset\U$. In the universe model
the operation has the direct description
\[
 \Op(r)/\Sigma_r\longrightarrow \Gr_{k^r}(\U)\longrightarrow X_{k^r},
 \qquad [h]\longmapsto h(M_k^{\otimes r}).
\]
Indeed the free operation on a point uses homotopy orbits,
which agree here with the quotient since the finite action is
free on a Hausdorff metrizable space. The pullback of
the tautological matrix bundle has frames over the ordered cover
given by $h$. Its transition functions are conjugations by the
tensor permutation representation on $(\C^k)^{\otimes r}$.
Let $V_{k,r}$ be the corresponding vector bundle on $B\Sigma_r$.

\begin{lem}\label{powerpair}
Under the comparison with rank sections, $P_r(z)$ is represented
by the trivial oriented line with section $[V_{k,r}]$. In particular
its underlying twist is trivial. In the multiplicative space of
units after inverting $k$, the same operation on the scalar $k$
is $[V_{k,r}]$ in rank $k^r$.
\end{lem}
\begin{proof}
In the permutative matrix category this is the action of the
symmetry on the tensor word of $r$ equal objects, by conjugation.
The action lifts to the genuine unitary representation just given.
Use the degree-zero comparison of Theorem~\ref{unitbar}. Equivalently
evaluate the free commutative space at the trivial $k$-space in
the unitary groupoid and then apply the multiplicative class map.
The comparisons are maps of commutative spaces, so give the same
operation. This argument works on the entire $B\Sigma_r$.
\end{proof}

For a finite connected CW complex $S$ mapping to $B\Sigma_r$,
write $e=[V_{k,r}]-k^r$ on $S$. By \eqref{orbit}, after $t$
stabilizations the operation is homotopic to the constant point
of the resulting grade precisely when
\begin{equation}\label{test}
             k^t e\in k^{r+t}\widetilde R_l^0(S).
\end{equation}
In fact $k^t[V]=k^{r+t}u$ requires a unit $u$ of rank one,
and every reduced correction to one is allowed. Cancelling
$k^t$ in \eqref{test} would lose exactly the phenomenon we
wish to study.

\subsection{The prime cyclic calculation}

The prime case already illustrates the difference between
additive order and divisibility. The order calculation below
is a direct application of the reduced regular representation
calculation of Atiyah \cite[Lemma 5.1 and Corollary 5.2]{Atiyah}.
We give the cyclotomic description to track the rank multiple
at the same time.

Let $p$ be prime, let $C_p$ act by a $p$-cycle and take
$L_p^{2d+1}=S(\C^{d+1})/C_p$ for the scalar action by a primitive
root. These lens spaces with their standard cell structures
exhaust $BC_p$. Put
\[
 R(C_p)=\Z[z]/(z^p-1),\quad I=(z-1),\qquad
 \rho=1+z+\cdots+z^{p-1},\quad
 b_p(k)=\frac{k^p-k}{p}.
\]
Here $R(C_p)$ denotes the complex representation ring and $z$ is the scalar character. The words of length
$p$ on $k$ letters form a permutation basis. Exactly $k$ words
are fixed, and all other orbits are free. Consequently
\begin{equation}\label{word}
 V_{k,p}|_{BC_p}\ \text{comes from } k\cdot1+b_p(k)\rho,
 \qquad e=b_p(k)(\rho-p).
\end{equation}

\begin{lem}[Cyclotomic coordinate]\label{cycl}
Write $\zeta=\zeta_p$, $\lambda=\zeta-1$ and
$\mathcal O=\Z_{(p)}[\zeta]$. Then
\[
 K^0(L_p^{2d+1})=R(C_p)/I^{d+1},\qquad
 \widetilde K^0(L_p^{2d+1})_{(p)}
       \cong\lambda\mathcal O/\lambda^{d+1}\mathcal O.
\]
In the second formula $e$ corresponds to $-p b_p(k)$, and
$v_\lambda(p)=p-1$. The reduced integral group is finite
$p$-primary.
\end{lem}
\begin{proof}
Free descent identifies the first group with equivariant $K^0$
of the sphere. Apply the disk-sphere sequence and the equivariant
complex Thom isomorphism \cite{SegalK}. The Euler class is
$(1-z^{-1})^{d+1}$, an associate of $(z-1)^{d+1}$, and the odd
group of the equivariant point is zero. Evaluation at $\zeta$
has kernel generated by $\rho$, whose multiples are integral
multiples since $z\rho=\rho$. Its restriction to $I$ is therefore
injective, with image $(\zeta-1)\Z[\zeta]$. Each $I^h$ maps
onto the corresponding power of this ideal. Finally
$\prod_{a=1}^{p-1}(1-\zeta^a)=p$, with each factor an associate
of $\lambda$ locally at $p$. Equivalently the translated cyclotomic
polynomial is Eisenstein. Thus $\mathcal O$ is the discrete
valuation ring at the unique prime over $p$, with residue field
$\mathbb F_p$. The ideal quotients are already finite $p$-groups before
localization. Evaluation of \eqref{word} gives the stated value.
\end{proof}

\begin{thm}[Exact number of stabilizations]\label{lens}
Let $p\mid k$, $s=v_p(k)>0$, and $d,t\ge0$. The composite
\[
 L_p^{2d+1}\to BC_p\to B\Sigma_p\xrightarrow{P_p(z)}
 X_{k^p}\xrightarrow{\ \otimes M_{k^t}\ } X_{k^{p+t}}
\]
is homotopic to the constant class if and only if
$d+1\le(t+1)s(p-1)$. Thus the least $t$ is
\[
           \left\lceil\frac{d+1}{s(p-1)}\right\rceil-1 .
\]
The same test holds on the standard $2d$-skeleton.
\end{thm}
\begin{proof}
The auxiliary coefficient localization does not change the
reduced group because $p\nmid l$. Since $p\mid k$, the valuation
of $b_p(k)$ at $p$ is $s-1$. Thus a representative for $k^te$
has $\lambda$-valuation $(t+1)s(p-1)$. The subgroup of multiples
of $k^{p+t}$ in the reduced group is the image of
$\lambda^{1+(p+t)s(p-1)}\mathcal O$. Its threshold strictly
exceeds the valuation just computed. Condition \eqref{test} is
therefore possible exactly when $k^te$ is zero modulo
$\lambda^{d+1}$. This proves the test.
For the even skeleton, the relative group in degree zero of
the single omitted odd cell vanishes, so restriction is injective.
It is also surjective on reduced groups: the connecting map lands
in $\Z$, whereas the reduced group of the even skeleton is finite
by the cellular rational calculation and the Chern character.
Here the cellular boundary from a positive even cell is $p$ and
from an odd cell is zero. For $d=0$ the assertion is immediate.
\end{proof}

\begin{ex}[A family of tensor squares]
Let $k=p=2$, $l$ odd. On $\R P^{2d+1}$ write $a=[L]-1$ for
the reduced complex sign line. Then
\[
          \widetilde K^0=\Z/2^d\{a\},\qquad [V_{2,2}]=4+a .
\]
Indeed the flip on $\C^2\otimes\C^2$ has a three-dimensional
symmetric part and a one-dimensional alternating part. The
corresponding matrix bundle is $\End(\C^3\oplus L)$. At stage
$t$ the reduced class is $2^t a$ and the rank is $2^{2+t}$.
It first becomes equivalent to a constant section at $t=d$.
For example on $\R P^7$ the initial matrix size is four and the
successive sizes are eight, sixteen and thirty-two. The class
first vanishes at thirty-two along these doublings.
\end{ex}

\begin{ex}[An odd prime]
For $p=k=3$, the representation on words has three fixed words
and eight free orbits. On $L_3^5$ the resulting rank-$27$
section is nonconstant as a pair and becomes constant after one
tripling. On $L_3^{13}$ it requires three triplings.
\end{ex}

\section{Tensor permutation representations and sharp stabilization}\label{arbitrary}

For a single cycle of prime order the fixed words and free
orbits suffice. For a general symmetric group there are two
difficulties. A Sylow subgroup can have many nested blocks, and
a class which is nonzero on a test complex could still satisfy
the divisibility condition \eqref{test}. We treat the first by
induction on wreath products and the second by choosing a
cyclic test in the first possible dimension.

\subsection{First detection in arbitrary arity}\label{exact}
Continue to assume $k,l\ge2$ relatively prime. For $r\ge1$ put
\[
                e_{k,r}=[V_{k,r}]-k^r .
\]
We use the same notation for a representation and its associated
bundle, and for the pullback of a class to a test complex $S$.
Unless real theory is specified, the groups on $S$ are complex
$K$-groups, localized as indicated. All assertions of skeletal
vanishing on classifying spaces can be read on finite skeleta.
The results on $e_{k,r}$ are independent of the flag comparison.
Their application to matrix universes uses Lemma~\ref{powerpair}
and the rank condition \eqref{test}.

Fix $p\mid k$. Put $s=v_p(k)$, $\theta=p-1$, and for each
$a\ge1$ with $p^a\le r$ define
\[
 r=u_a p^a+f_a,\quad 0\le f_a<p^a,\qquad
 B_a=su_a p^{a-1},\qquad
 h_a(w)=B_a+\max(0,w+sf_a-a+1).
\]
Here $w\ge0$ is an arbitrary integer. Write
$h(w)=\min_a h_a(w)$, with empty minimum $+\infty$.

\begin{thm}[First detecting dimension]\label{firstdim}
On every finite CW complex $S$ of dimension less than $2\theta h(w)$
mapping to $B\Sigma_r$, the class $p^w e_{k,r}$ vanishes in
$\widetilde K^0(S)_{(p)}$. When $h(w)$ is finite, there is a
connected complex of dimension exactly $2\theta h(w)$ on which
\begin{equation}\label{fail}
 p^w e_{k,r}\notin p^{w+sr}\widetilde K^0(S)_{(p)} .
\end{equation}
For any minimizing $a$ one may take the even skeleton of a lens
space for $C_{p^a}$, acting on the slots by $u_a$ disjoint
$p^a$-cycles and $f_a$ fixed points.
\end{thm}

\noindent The first statement concerns actual vanishing. The
second excludes even the weaker rank divisibility. This distinction
is why the theorem determines the minimal number of stabilizations.
In particular, at arity $p^a$ the bound for a single
wreath product is attained for \emph{each} $w$.

We first prove the vanishing assertion by transfer from a Sylow
subgroup. Section~\ref{lower} proves the converse. We then
derive the exact primary order and the stabilization formula in
Section~\ref{corollaries}.

\subsection{External powers and the wreath-product estimate}\label{blocksection}
Use the filtration $\FF^b$ defined by vanishing on the
$(2\theta b-1)$-skeleton, with $\FF^0$ the whole group.
This convention and Lemma~\ref{atiyah} apply to every prime $p$
with $\theta=p-1$, independently of the size $k$.
The cellular approximation theorem gives naturality, also for
changes of CW model. External products add filtration indices,
as follows from the product cells or relative products, and
ordinary products do so by the diagonal. For a finite covering
$\pi$, direct image of vector bundles gives a transfer $\pi_!$
preserving filtration. Restrict over the base skeleton and use
the lifted CW structure. The projection formula is
$\pi_!\pi^*v=v\cdot\pi_!1$.

\begin{lem}[The power of the reduced class]\label{atiyah}
For a finite CW complex $Y$ put $Z=EC_p\times_{C_p}Y^p$ with
cyclic permutation of the coordinates. Write $P$ for the
external cyclic tensor power, followed by passage to the Borel
construction. For $e\in\FF^bK^0(Y)$ and an integer $K\ge1$, the following hold.
\begin{enumerate}
\item $P(e)\in\FF^{pb}K^0(Z)$.
\item In $P(K+e)$ the two pure terms are $P(K)$ and $P(e)$.
For every orbit of nonempty proper subsets $J$ of the $p$ slots
there is one further term
\[
 \pi_!\left(K^{p-|J|}\prod_{i\in J}\pr_i^*e\right),
 \quad \pi:EC_p\times Y^p\longrightarrow Z.
\]
Use any representative of that orbit.
\end{enumerate}
These statements hold on every finite skeleton. They also apply
to the finite-type classifying spaces used below.
\end{lem}
\begin{proof}
For part~1 take $b>0$ and $Y_0=Y^{(2\theta b-1)}$. A lift of $e$
to $K^0(Y,Y_0)$ exists by exactness. Represent it by a bounded
complex of vector bundles exact on $Y_0$. Its external tensor
power, with the graded permutation signs, is equivariantly exact
where at least one coordinate lies in $Y_0$. Indeed over each
such tuple one has an exact tensor factor. Acyclicity is preserved
by tensor products of complexes of vector spaces. This gives
the relative power of Atiyah
\cite[Proposition 3.2 and Corollary 3.3]{Atiyah}.
Take Borel constructions. Use free cells for $EC_p$ and product
cells on $Y^p$. In the quotient, an open cell of dimension below
$2\theta pb$ must have at least one of its $Y$-coordinates in
$Y_0$. Freeness on the first factor ensures that taking the
quotient introduces no lower-dimensional cells. This proves the
vanishing. This is also the argument of
\cite[Proposition 4.2]{Atiyah} restricted to the cyclic subgroup.

For part~2 choose a complex representing $e$ and form its direct
sum with the trivial rank-$K$ bundle in degree zero. The tensor
power splits into summands indexed by choices of the slots using
the complex. A nonidentity element of $C_p$ acts transitively
on the slots, so no mixed choice is fixed by it. The direct sum
over each mixed orbit descends to the direct image from the
cover of the summand at one representative. On that cover
the class is the ordinary external product indicated above.
The signs have already entered the graded action. The free orbit
leaves no extra stabilizer character. This argument works for
virtual $e$ by the well-defined relative tensor-power operation.
It in particular includes $p=2$.

For an estimate on a skeleton of dimension $D$ it suffices to
use the $D$-skeleta of $EC_p$ and $Y$ in this product-cell
argument. The group classifying spaces can be chosen with finite
skeleta. All operations used here commute with restriction to
these finite approximations. No claim that equality on all
skeleta detects arbitrary infinite-space classes is needed.
\end{proof}

In the mixed terms a scalar may be put on any selected reduced
factor on the cover before taking the transfer. The pure power
requires the graded equivariant operation itself.

\begin{lem}[Filtration on an iterated wreath product]\label{oneblock}
Let $W_1=C_p$ and $W_a=W_{a-1}^p\rtimes C_p$ for $a\ge2$,
acting on $p^a$ letters by permuting $p$ equal blocks and acting
within them. Put $b_a=sp^{a-1}$, $E_a=e_{k,p^a}|_{BW_a}$.
For every $w\ge0$ one has integrally
\[
                  p^w E_a\in\FF^{\,b_a+(w-a+1)_+},
             \qquad z_+=\max(0,z).
\]
\end{lem}
\begin{proof}
\emph{One cycle.}
Let $\rho$ be the regular representation of $C_p$,
$U=\rho-p$, $x=z-1$ for a faithful line character $z$.
In the $K$-ring of any finite skeleton, $(1+x)^p=1$ implies
$px=-x^p u^{-1}$ for
$u=1+\sum_{i=2}^{p-1}\binom pi x^{i-1}/p$.
Here $u$ is a unit by nilpotence. In
$U=\sum_{i=1}^{p-1}\binom p{i+1}x^i$ all coefficients before the
last are divisible by $p$. Since $x$ begins in ordinary filtration
two, $U\in\FF^1$. Also $\rho^2=p\rho$, hence $pU=-U^2$.
There are $k$ fixed words and $(k^p-k)/p$ free orbits, so
\[
 E_1=((k^p-k)/p)U,\qquad v_p((k^p-k)/p)=s-1 .
\]
It follows that $p^w E_1\in\FF^{s+w}$, as desired.

\emph{Induction at $w=0$.}
Suppose all exponents have been handled at $a-1$.
Set $b=b_{a-1}$, $B=b_a=pb$, $K=k^{p^{a-1}}$, $e=E_{a-1}$.
Then $v_p(K)=B$. With $Y=BW_{a-1}$, the Borel space of
Lemma~\ref{atiyah} models $BW_a$. Indeed the product of $EC_p$
and $p$ copies of $EW_{a-1}$ is a contractible free $W_a$-space,
and one can divide first by the base subgroup. Grouping the tensor
letters into $p$ blocks identifies $E_a$ with $P(K+e)-K^p$.
\begin{itemize}
\item The term $P(K)-K^p$ is pulled back from the single cycle
at alphabet size $K$. Its filtration is at least $B$. Even
a constant rank contributes a nontrivial tensor permutation.
\item $P(e)$ has filtration at least $pb=B$ by
Lemma~\ref{atiyah}.
\item For $1\le j<p$ reduced slots, put the entire scalar
$K^{p-j}$ on one such slot before taking transfer. The induction
hypothesis gives filtration at least
\[
 jb+\bigl(B(p-j)-(a-2)\bigr)_+\ \ge\ B.
\]
Indeed $b=sp^{a-2}\ge a-2$ and $p-j\ge1$.
\end{itemize}
This proves the initial case at $a$ using only results at $a-1$.

\emph{Raising $w$.}
Restrict to $W_{a-1}^p$ and transfer back. The sheets form the
inflated regular bundle $\rho=p+U$ of the quotient $C_p$, so
\begin{equation}\label{corr}
 p^w E_a=\Tr\res(p^{w-1}E_a)-U p^{w-1}E_a.
\end{equation}
The correction on the right has filtration at least
$B+1+(w-a)_+\ge B+(w-a+1)_+$ by induction on $w$.
In the restriction the cyclic action disappears and one expands
the ordinary product $\prod_{i=1}^p(K+e_i)-K^p$, with
$e_i=\pr_i^* e$. For $j$ reduced factors the filtration after
multiplication by $p^{w-1}$ is at least
\[
  jb+\bigl(w-a+1+B(p-j)\bigr)_+.
\]
For $j=p$ this is exactly the required bound. For $j<p$ and
$w-a+1\ge0$, use $B(p-j)\ge B$. For $j<p$ and $w-a+1<0$,
use $w-a+1\ge-(a-2)$ and $jb\ge a-2$. In all cases transfer
preserves the estimate. Thus both terms of \eqref{corr} have the
claimed filtration. This completes both inductions.
\end{proof}

\subsection{Passing from the blocks to all permutations}\label{sylow}
\begin{proof}[Proof of the vanishing assertion of Theorem~\ref{firstdim}]
Write $r=\sum_{i\ge0}d_i p^i$ in base $p$.
A Sylow subgroup $P\le\Sigma_r$ is a product of $d_i$ copies
of $W_i$ for each $i>0$, with $d_0$ fixed slots. The order
calculation is
\[
 v_p(|W_i|)=\frac{p^i-1}{p-1},\qquad
 \sum_{i\ge1}d_i\frac{p^i-1}{p-1}=\sum_{j\ge1}\lfloor r/p^j\rfloor.
\]
There are no positive blocks when $r<p$ and the restriction
of $e_{k,r}$ to $P$ is then zero.

For $r\ge p$ expand the restricted tensor product by writing
the class of each block as its rank plus its reduced class.
The pure rank cancels. In a remaining term let $J$ be the
nonempty set of blocks contributing reduced factors, $a$ the
smallest exponent of a block in $J$, and $M$ the total number
of slots outside $J$, including fixed slots. Write $a_i$ for
the exponent of block $i$. Then
\[
 M=r-\sum_{i\in J}p^{a_i},\qquad B_J=s\sum_{i\in J}p^{a_i-1}.
\]
Put the entire $p^w k^M$ on one of the smallest blocks in $J$.
Lemma~\ref{oneblock} gives the lower bound on filtration
\begin{equation}\label{lowerfil}
                 B_J+(w+sM-a+1)_+.
\end{equation}
All slots in blocks of exponent smaller than $a$ are outside
$J$ and number $f_a$. Hence $M=f_a+c p^a$ for some $c\ge0$.
If $c=0$ then \eqref{lowerfil} equals $h_a(w)$. If $c\ge1$ then
\[
 \begin{aligned}
 B_J+sM
    &= B_a+sf_a+s(p-1)c p^{a-1}\\
    &\ge B_a+sf_a+a,
 \end{aligned}
\]
because $(p-1)p^{a-1}\ge a$. In this case \eqref{lowerfil}
is at least $B_a+w+sf_a+1$, hence at least $h_a(w)$.
This inequality avoids any assumption that every possible $a$
is present in the base-$p$ digits. Taking a minimum over
\emph{all} $a$ is valid for this lower bound on filtration.
The matching cyclic tests will justify the full index set.

Thus on $P$ the multiple $p^w e_{k,r}$ vanishes on all complexes
of dimension below $2\theta h(w)$. Given a map of such a finite
complex $S$ into $B\Sigma_r$, pull back the cover associated to
$P$. The cover has the same dimension and the bundle there has
a reduction to $P$. Transfer back multiplies the class by a sheet
bundle of rank $[\Sigma_r:P]$ prime to $p$. It is a unit
$p$-locally, since its reduced part is nilpotent. This proves
the first half of Theorem~\ref{firstdim}. The reasoning also
applies for $r<p$ using the trivial subgroup.
\end{proof}

\subsection{Cyclic restriction and the first nonzero class}\label{lower}

We now prove sharpness. For $q=p^a$ write $z$ for the scalar
character of $C_q$ and $x=z-1$. Denote the standard $2d$-skeleton
of $BC_q$ by $S_q(d)$. As in Lemma~\ref{cycl} and
Theorem~\ref{lens}, equivariant Thom theory and restriction from
the odd lens space give
\begin{equation}\label{lensring}
 K^0(S_q(d))_{(p)}
 \cong K^0(L_q^{2d+1})_{(p)}
 \cong A_d(q):=\Z_{(p)}[x]/\bigl(x^{d+1},(1+x)^q-1\bigr).
\end{equation}
Indeed, in positive dimensions the cellular boundaries of
the lens space alternate between $q$ from even cells and zero
from odd cells. This gives the same finiteness argument for the
even skeleton as for $q=p$. Put $I=(x)$ in $A_d(q)$.

The order calculation we need has a classical precedent in
Yanagida's calculation of the powers of the orientation in the
periodic summand of $p$-local complex $K$-theory
\cite[Proposition 3.1(1)]{Yanagida}, stated there for $a\ge2$,
$d\ge p$ in our notation. We give the short argument
in the coordinate $z-1$, including the first nonzero term and
all small dimensions.

\begin{lem}[Powers of the lens-space generator]\label{lensorder}
For $i\ge1$ and $w\ge0$ put $m=i+(p-1)(w-a+1)_+$.
Then $p^wx^i\in I^m$. If $m\le d$ its image in $I^m/I^{m+1}$
is nonzero. Thus for $1\le i\le d$ the order of $x^i$ is
\[
                       p^{a+\lfloor(d-i)/(p-1)\rfloor}.
\]
\end{lem}
\begin{proof}
For $1\le i\le d$, $I^i/I^{i+1}$ is cyclic of order $q$ on
$x^i$. Indeed the first term of $\Delta=(1+x)^q-1$ is $qx$.
If a multiple of $\Delta$ has no terms below $x^i$, then its
multiplier has no terms below $x^{i-1}$, working modulo $x^{d+1}$.
This proves the assertion for $w<a$.

For $1\le j\le q$ one has $v_p\binom qj=a-v_p(j)$, since
$\binom{q-1}{j-1}$ is a unit modulo $p$ by expansion of
$(1+x)^{q-1}$ over $\mathbb F_p$. Collect the terms in $\Delta$
with $p\nmid j$ as $p^a x U(x)$, where $U(0)=1$. For $w\ge a$,
multiplication by $p^{w-a}x^{i-1}$ gives
\[
 U(x)p^wx^i
   =-\sum_{\substack{2\le j\le q\\p\mid j}}
         c_j p^{w-v_p(j)}x^{i+j-1},
 \qquad c_j\in\Z_{(p)}^\times .
\]
Induct on $w$ simultaneously for all $i$. With $v=v_p(j)$ the
summand has filtration in the powers of $I$ at least
\[
 i+j-1+(p-1)(w-a+1-v)_+\ \ge\ m .
\]
For $p\mid j$ one has $j-1\ge p^v-1\ge(p-1)v$, with equality
throughout only for $j=p$. This term alone reaches $m$, and
its leading class is nonzero by induction if $m\le d$. The unit
$U(x)$ preserves this assertion. The order follows by taking
the first $w$ for which $m>d$.
\end{proof}

To identify the particular class furnished by tensor powers
we use the Euler class of the sum of the faithful characters.
Its character values below are the calculation of
Balderrama--Hou--Zhang \cite[Example 4.1.8]{BHZ}. Their more
general work relates marks of cyclic sets and equivariant
$K$-theory. Here one additional term, supported at the identity
of the group, records the dimension of the word representation.

\begin{prop}[The tensor class on a single cycle]\label{cyclicunit}
Suppose $K=p^\sigma c$, $\sigma\ge1$, $p\nmid c$, and let $C_q$
act regularly on the $q$ slots. Put $B=\sigma p^{a-1}$,
$J=(p-1)B$. In $A_d(q)$ one has
\[
             F_K:=e_{K,q}|_{C_q}=x^J u,\qquad u\in A_d(q)^\times .
\]
In particular the class is zero for $d<J$.
\end{prop}
\begin{proof}
Write $\rho_q=\sum_{b=0}^{q-1}z^b$ and set
\[
 D_q=\lambda_{-1}\Bigl(\bigoplus_{\substack{1\le b<q\\p\nmid b}}
                   z^b\Bigr)=\prod_{\substack{1\le b<q\\p\nmid b}}(1-z^b).
\]
Here $\lambda_{-1}$ is the alternating sum of exterior powers.
If $g$ has order $p^i>1$, its primitive eigenvalues in this sum
of characters occur with multiplicity $p^{a-i}$, and
$D_q(g)=\Phi_{p^i}(1)^{p^{a-i}}=p^{p^{a-i}}$. A word fixed by
$g$ is constant on each of its $p^{a-i}$ orbits. Comparing
characters, including at the identity, gives the equality in
$R(C_q)$
\begin{equation}\label{wordEuler}
              V_{p^\sigma,q}|_{C_q}
                  =D_q^\sigma+p^{\sigma q-a}\rho_q .
\end{equation}
The exponent is nonnegative. Every factor $1-z^b$ in $D_q$ is
$x$ times a unit in the ring \eqref{lensring}, with constant
coefficient $-b$ in the quotient by $x$ after division. Hence
$D_q^\sigma$ is $x^J$ times a unit.

After subtracting the rank, the remaining correction is
\[
           p^{\sigma q-a}(\rho_q-q)
               =p^{\sigma q-a}\sum_{j=2}^q\binom qj x^{j-1}.
\]
By Lemma~\ref{lensorder} its $j$th term lies in $I$ to a power
at least
\[
 j-1+(p-1)(\sigma q-v_p(j)-a+1)_+
       \ \ge\ (p-1)(\sigma q-a+1)\ \ge\ J+(p-1).
\]
Here $j-1\ge(p-1)v_p(j)$ and
$\sigma q-B=(p-1)B\ge a$. Thus the correction cannot change
the first term. Finally, separating the two tensor factors of
the alphabet gives
\[
           F_K= F_{p^\sigma}\,[V_{c,q}|_{C_q}]+p^{\sigma q}F_c .
\]
The rank $c^q$ is a unit locally at $p$, and $I$ is nilpotent.
The last term belongs to $I^{J+1}$ by the same lemma, since
$F_c\in I$. This proves the claimed factorization, also when
$I^J=0$.
\end{proof}

\begin{proof}[Completion of the proof of Theorem~\ref{firstdim}]
For any admissible $a$ act by $u=u_a$ cycles of length $q=p^a$
and $f=f_a$ fixed points. Regroup the letters at corresponding
positions in the cycles. On this cyclic subgroup one obtains
\begin{equation}\label{regroup}
                    e_{k,r}|_{C_q}=k^f F_{k^u}.
\end{equation}
Take $\sigma=su$, $B=B_a$, $w'=w+sf$. Up to a scalar unit,
$p^w e_{k,r}$ restricts to $p^{w'}F_{k^u}$. By
Proposition~\ref{cyclicunit} and Lemma~\ref{lensorder} its first
nonzero power of $I$ occurs at
\[
             d_0=(p-1)\bigl(B+(w'-a+1)_+\bigr)=\theta h_a(w).
\]
In particular its restriction to $S_q(d_0)$ is nonzero. On this
skeleton the exponent of the reduced $p$-local group is the
order of $x$, since $I$ is generated by $x$ as an ideal.
Lemma~\ref{lensorder} gives
\[
  p^{a+\lfloor(d_0-1)/\theta\rfloor}
     =p^{a+B+(w'-a+1)_+-1}\le p^{w'+\sigma q}=p^{w+sr}.
\]
Indeed $\sigma q-B\ge a$ and $(w'-a+1)_+\le w'$.
Thus the rank multiple in
\eqref{fail} is zero on the witness. Taking a minimizing $a$
proves the second half of the theorem.
\end{proof}

\subsection{A character test for the cyclic lower bound}\label{charactercheck}
There is a second way to see the size of the cyclic obstruction.
It exhibits the contribution from elements of order $p$, even
when the detecting cycle has much higher order. The test is a
scalar version of the determinant pairing for spherical space
forms studied by Gilkey \cite[Sections 3--4]{Gilkey}. We only
need the following elementary root sum.

\begin{prop}\label{charsum}
In the notation of Proposition~\ref{cyclicunit} put
$m=(p-1)H$ with $H\ge B$. For a reduced character $P$ let
\[
  \Theta_m(P)=\frac{1}{q}
         \sum_{\substack{\zeta^q=1\\\zeta\ne1}}
                  \frac{P(\zeta)}{(1-\zeta)^m}.
\]
It induces an additive map $I\to\Q/\Z_{(p)}$ for $I=(x)$ in $A_m(q)$.
Before reducing modulo $\Z_{(p)}$, the value on the reduced
word character satisfies
\[
                     v_p(\Theta_m(F_K))=B-H-a .
\]
Thus this single test detects the full additive order
$p^{H+a-B}$ on $S_q(m)$.
\end{prop}
\begin{proof}
The sum is rational by Galois invariance. The relation $z^q=1$
is respected. A multiple of $(z-1)^{m+1}$ leaves, after division,
a polynomial over $\Z_{(p)}$ vanishing at $1$. Its average over
all roots is $p$-integral by character orthogonality.

Normalize the valuation by $v_p(p)=1$ in the cyclotomic extension
at $p$. At a primitive $p^i$th root the numerator is
$K^{p^{a-i}}-K^q$, of valuation $B/p^{i-1}$, and
$v_p(1-\zeta)=1/((p-1)p^{i-1})$. The corresponding summand,
including $1/q$, has valuation $-a+(B-H)/p^{i-1}$. In each group
of roots of the same order divide by one of its summands.
The other ratios reduce to $b^{-m}=1$ in the residue field for
$b$ prime to $p$, by replacing $\zeta$ with $\zeta^b$. For $i=1$
the sum of the ratios is a unit. For $i>1$ it reduces to zero
because $p$ divides $\varphi(p^i)$. Hence the roots of order $p$
give the unique group of least valuation, even at $H=B$.
This proves the formula. Its denominator gives the lower bound,
which agrees with the upper bound from Lemma~\ref{lensorder}
and Proposition~\ref{cyclicunit}.
\end{proof}

\subsection{Additive order and the least number of stabilizations}\label{corollaries}
Let $d\ge0$ be an integer. For each prime $p\mid k$ put
$H=\lfloor d/(p-1)\rfloor$, using $s,B_a,f_a$ for this prime.
Define
\[
 L_p(d)=\max\left(\{0\}\cup
 \left\{H+a-B_a-s f_a:\ p^a\le r,\ a\ge1,\ H\ge B_a\right\}\right).
\]
The following two consequences distinguish the exponent of an
additive obstruction from the number of constant tensor factors.

\begin{cor}[Exact primary order]\label{order}
On the $2d$-skeleton or the $(2d+1)$-skeleton of a finite-type
CW model of $B\Sigma_r$, the $p$-local additive order of $e_{k,r}$
is precisely $p^{L_p(d)}$. The zero element has order one.
For any $w\ge0$ the two conditions below are equivalent
when each is required for every finite test complex of dimension
at most $2d$ (or at most $2d+1$).
\[
 p^w e_{k,r}=0\text{ locally at }p
 \qquad\Longleftrightarrow\qquad
 p^w e_{k,r}\in p^{w+sr}\widetilde K^0(-)_{(p)} .
\]
They hold just for $w\ge L_p(d)$. This universal equivalence
does not assert equivalence of the two conditions on each
individual complex.
\end{cor}
\begin{proof}
A failure can occur in the given dimension exactly when
$h(w)\le H$, by Theorem~\ref{firstdim}. For any particular $a$,
$h_a(w)\le H$ is equivalent to
\[
              H\ge B_a\quad\text{and}\quad
              w\le H+a-B_a-s f_a-1 .
\]
Taking the union gives $w<L_p(d)$. The even-dimensional
witness factors up to homotopy through either skeleton by cellular
approximation, and nondivisibility persists on the skeleton
since divisibility pulls back. This proves both conclusions.
\end{proof}

\begin{cor}[Sharp stabilization in arbitrary arity]\label{round}
The largest minimum $t$ in \eqref{test} among all finite test
complexes of dimension at most $2d$ or at most $2d+1$ equals
\[
                  \boxed{\displaystyle
                  T_r(d)=\max_{p\mid k}
                   \left\lceil\frac{L_p(d)}{v_p(k)}\right\rceil.}
\]
A positive maximum can be witnessed by a single cyclic subgroup
and a lens-space skeleton.
\end{cor}
\begin{proof}
At $p\mid k$ write $k=p^s c$ with $c$ a $p$-local unit.
Then \eqref{test} is exactly the divisibility test of
Corollary~\ref{order} at $w=st$. For the other primes there
is no obstruction because $k$ is a local unit. The global
membership test is detected at $p\mid k$ since the quotient by
the rank multiple is killed by $k^{r+t}$ and $l$ is prime to $k$.
When the maximum is positive take $t=T_r(d)-1$ and one maximizing
prime. The cyclic witness fails the test at that $t$ and therefore
at every smaller $t$, since membership persists under further
stabilization. The universal upper bound finishes the proof.
\end{proof}

\topic{Sharpness of the wreath-product estimate.}
For $r=p^a$ and $w\ge0$, compare $h_i(w)=sp^{a-1}+(w-i+1)_+$
for $1\le i\le a$. The minimum is attained at $a$.
The regular $p^a$-cycle lies in $W_a$ up to conjugacy, since
its cyclic subgroup is contained in some Sylow subgroup. Thus
\[
 p^w E_a \in \FF^{b_a+(w-a+1)_+}
          \ \setminus\ \FF^{b_a+(w-a+1)_++1}
\]
even after localization at $p$. In the first possible even
dimension $2(p-1)sp^{a-1}$ the order is $p^a$.
This proves Theorem~\ref{introdetect} and shows that the shift
$w-a+1$ in Lemma~\ref{oneblock} is sharp.

\topic{Small arities.}
For $p=k=2$, $r=4$ and $d=2$, the reduced polynomial for
the $4$-cycle is $20x+13x^2+3x^3$. On the even four-skeleton
the relations are $4x=-6x^2$, $4x^2=0$, $x^3=0$. Hence the
class is $-17x^2$ of order four. The relation lattice shows
$x^2$ has exact order four, and $16$ kills the reduced group.
A single transposition contributes zero in this dimension.
For $k=4,r=4,d=4$ the order at two is still four, but one
stabilization suffices. For $k=6,r=6,d=5$ the two exponents
$L_2,L_3$ are $3,1$ respectively. Therefore three stabilizations
suffice and are necessary. Dividing by $s$ and rounding comes
only after calculation of the primary order.

\subsection{The graded sign in the first wreath product}
The $4$-cycle computation has a useful independent check inside
$W_2=(C_2\times C_2)\rtimes C_2$. Keep $p=k=2$. In the first
block the rank is $K=4$ and the reduced class on $BC_2$ is
$e=L-1$ for the sign line $L$. In the second block the three
contributions are
\[
              E_2=6U+P(L-1)+\Tr(4e_1),
\]
where $U$ is the reduced sign of the outer $C_2$ and $e_1$ is
the first inner class on the double cover. The transfer term
has filtration at least three, since $4e_1=e_1^3$.
It vanishes on the four-skeleton.

Choose the $4$-cycle $g$ that swaps the two blocks and flips
one inner pair, so $g^2$ flips both pairs. Write $z(g)=i$.
The restriction of $U$ to $\langle g\rangle$ is $z^2-1$.
Thus $6U=12x+6x^2=0$ on this four-skeleton. To compute
$P(L-1)$ take $L$ in even degree and the trivial line in odd
degree. The even-even tensor has character $z^2$, since $g$
flips one inner pair. The odd-odd tensor has character $z^2$
as well, now from the graded sign of the swap. On the two
mixed tensors $g$ interchanges them and its square is $-1$,
giving characters $z$ and $z^3$ in odd degree. Hence
\[
  P(L-1)|_{C_4}=2z^2-z-z^3=-x^2-x^3 .
\]
On the four-skeleton this equals $-x^2=-17x^2$, in agreement
with the word calculation. Omitting the graded sign would
replace one $z^2$ by $1$ and introduce a spurious linear term.
This example tests the pure reduced term and the transfer term
separately, precisely where the use of virtual classes matters.

\subsection{Special cases and the role of the dimension}

\begin{cor}[One moving cycle]\label{sharp}
If $p$ is the smallest prime divisor of $k$, the exact bound
for $P_p(z)$ on all finite complexes of dimension at most $2d$
or $2d+1$ is the number of Theorem~\ref{lens}.
More generally, if $r<2p$ for each $p\mid k$ with $p\le r$, then
\[
 T_r(d)=
 \max\left(\{0\}\cup
 \left\{\left\lceil\frac{d+1}{v_p(k)(p-1)}\right\rceil
             -(r-p+1):p\mid k,\ p\le r\right\}\right).
\]
The right hand side is a lower bound without the hypothesis.
\end{cor}
\begin{proof}
Restriction to one $p$-cycle leaves $r-p$ fixed slots. The
calculation of Theorem~\ref{lens} replaces $t$ by $t+r-p$,
also in the rank multiple. This proves each lower bound. If
$r<2p$ only $a=1$, $u_1=1$, $f_1=r-p$ occur for that prime.
Corollary~\ref{round} therefore gives equality, since
$\lceil(d+1)/(s(p-1))\rceil=1+\lfloor H/s\rfloor$.
\end{proof}

\begin{ex}[The dimension cutoff]
For $k=2,r=8,d=3$, one has $H=3$ and every candidate has
$B_a=4$. The obstruction at two is already zero. Omitting
the condition $H\ge B_a$ would incorrectly predict two
stabilizations. At $d=4$ the $8$-cycle detects order eight.
\end{ex}

\begin{ex}[The detecting subgroup can change]\label{change72}
For $k=2$ and $r=72$ the minimum reduces to
\[
                 h(w)=\min\{36+(w-2)_+,35+w\}.
\]
Indeed $a=3$ minimizes over $1\le a\le3$ and $a=6$ over
$4\le a\le6$. For $w=0$ the unique minimizing type in
Theorem~\ref{firstdim} is a $64$-cycle with eight fixed slots.
For $w=2$ it is nine $8$-cycles. The $2$-primary order increases
from two at dimension $70$ to eight at dimension $72$. Thus,
even within the indicated family of cyclic tests, choosing
the longest possible moving cycle need not be optimal.
\end{ex}

\begin{rem}
The sharp dimension bound concerns universal permutation
operations. There is no such dimension-only bound for arbitrary
classes killed by group completion. For example on the two-complex
$S^1\cup_{p^b}e^2$ the reduced $K^0$ is $\Z/p^b$ by the cofiber
sequence. If $p\mid k$, use rank $k$ plus a generator. Its
localized section becomes constant after inverting $k$, but
\eqref{test} with initial rank $k$ requires $t\,v_p(k)\ge b$.
\end{rem}

\subsection{Primes not dividing the matrix size}\label{otherprimes}

Only the primes dividing $k$ enter the stabilization test.
For the additive order in integral complex $K$-theory we can
also handle all remaining primes. At these primes one moving
cycle of \emph{prime} length always suffices.

\begin{thm}[Order at the other primes]\label{coprimeorder}
Let $p\nmid k$, $k\ge2$, $w\ge0$, and write
$\lambda_p=v_p(k^p-k)\ge1$. If $r\ge p$, the first dimension
detecting $p^w e_{k,r}$ locally at $p$ is
$2(p-1)(\lambda_p+w)$. On either the $2d$- or $(2d+1)$-skeleton
of $B\Sigma_r$ the class $e_{k,r}$ has $p$-local
additive order
\[
            p^{(\lfloor d/(p-1)\rfloor+1-\lambda_p)_+}.
\]
For $r<p$ this order is one. Together with Corollary~\ref{order}
these formulas give the integral order by multiplying the
primary orders for $p\le r$.
\end{thm}
\begin{proof}
We compute the order of the integral class locally at $p$,
before inverting $l$. Use $\FF$ as before with $\theta=p-1$.
We prove
$p^w E_a\in\FF^{\lambda_p+w}$ for all $a\ge1$ and $w\ge0$.
For $a=1$ use \eqref{word}, since $b_p(k)$ has valuation
$\lambda_p-1$ and $pU=-U^2$ for $U=\rho-p\in\FF^1$.

Suppose the claim holds for $a-1$ at every $w$, and again put
$K=k^{p^{a-1}}$, $e=E_{a-1}$. In the expansion of
$P(K+e)-K^p$, the term $P(K)-K^p$ satisfies the same estimate, since
$K^{p-1}-1$ is divisible by $k^{p-1}-1$, and $K,k$ are units
at $p$. In each mixed summand of Lemma~\ref{atiyah} put $p^w$
on one reduced factor before transfer. That factor alone has
the required filtration.

For the pure term $A=P(e)$ we prove the stronger bound
\[
                    p^w A\in\FF^{p\lambda_p+(w-1)_+}.
\]
At $w=0$ this follows from Lemma~\ref{atiyah}. For $w\ge1$
restrict to $W_{a-1}^p$ and transfer back. The projection formula
as in \eqref{corr}, with $U$ inflated from the outer $C_p$, gives
\[
             p^w A=\Tr\res(p^{w-1}A)-U p^{w-1}A .
\]
On the cover $\res A$ is an ordinary product of $p$ inner
reduced classes. Assign $p^{w-1}$ to one factor. The previous
depth gives filtration at least
$(\lambda_p+w-1)+(p-1)\lambda_p=p\lambda_p+w-1$.
The correction has filtration at least
$1+p\lambda_p+(w-2)_+\ge p\lambda_p+w-1$ by induction on $w$.
This proves the stronger bound without assuming additivity of
$P$. It implies the required filtration $\lambda_p+w$ since
$(p-1)\lambda_p\ge1$.

On a product of blocks, every nonconstant term contains at least
one reduced factor. Assign $p^w$ to it and transfer from a Sylow
subgroup as in Section~\ref{sylow}. For $r\ge p$, restriction
to a single $p$-cycle gives $k^{r-p}b_p(k)U$. By Lemma~\ref{cycl},
the valuation of the corresponding element after multiplication
by $p^w$ is exactly $(p-1)(\lambda_p+w)$ in the cyclotomic
coordinate. This proves sharpness and the stated order. For
$p>r$ use transfer from the trivial group. Finally the class
on a finite skeleton is torsion, as it is killed rationally by
the same transfer argument.
\end{proof}

\begin{ex}[Integral order and constant tensor factors]\label{twelve}
On the four-skeleton of $B\Sigma_4$ the reduced class of
$(\C^2)^{\otimes4}$ has order $4$ at two by Corollary~\ref{order}
and order $3$ at three by Theorem~\ref{coprimeorder}.
Its integral order is $12$. Yet for every odd $l$ the operation
becomes constant after exactly two doublings. Indeed the
$3$-primary part is automatically divisible by any power of $2$
in \eqref{test}, whether or not $3$ has been inverted.
\end{ex}

\subsection{Uniform bounds and the Todd denominator}\label{todd}

Write
\[
      \mathfrak t_d=\prod_{p\le d+1}p^{\lfloor d/(p-1)\rfloor}.
\]
This is the classical denominator of the degree-$d$ Todd
polynomial, also called the Hirzebruch number
\cite[Theorem 3.4]{BV}. The following results give two
interpretations in terms of finite permutations.

\begin{cor}[Uniformity in the arity]\label{uniformarity}
For fixed $k,l$ the least number of constant factors of size $k$
sufficient for \emph{all} arities in dimensions at most $2d$
or $2d+1$ is
\[
       \max_{r\ge1} T_r(d)
             =\max_{p\mid k}\left\lfloor
                         \frac{d}{v_p(k)(p-1)}\right\rfloor .
\]
For fixed $k\ge2$ the least common additive annihilator of all
$e_{k,r}$ on the same dimension range in integral $K$-theory is
\[
       D_k(d)=\prod_{p\le d+1}
              p^{(\lfloor d/(p-1)\rfloor+1-v_p(k^p-k))_+}.
\]
It divides $\mathfrak t_d$. For any fixed $d$ and $l$ there
is a single size $k$ prime to $l$ and a single arity
$r=\max(1,d+1)$ for which $e_{k,r}$ has order $\mathfrak t_d$
on the indicated skeleton.
\end{cor}
\begin{proof}
At each prime write $H=\lfloor d/(p-1)\rfloor$. For $p\mid k$
one has $v_p(k^p-k)=s$ and $B_a\ge sp^{a-1}\ge s+a-1$.
Consequently $L_p(d)\le (H+1-s)_+$. At $r=p$ there is just
$a=1$ with $B_1=s$ and $f_1=0$, so equality holds even for $H<s$.
Write $H=sQ+b$ with $0\le b<s$. Then
\[
       \left\lceil\frac{(H+1-s)_+}{s}\right\rceil
               =Q=\left\lfloor\frac{d}{s(p-1)}\right\rfloor .
\]
Taking $r=p$ for a prime attaining the largest rounded value
gives the first assertion by Corollary~\ref{round}.

For the least common additive annihilator, maximize the order
separately at each prime. The calculation just made applies at
$p\mid k$, and Theorem~\ref{coprimeorder} gives the maximum
already at $r=p$ for $p\nmid k$. Each valuation $v_p(k^p-k)$
is at least one, so $D_k(d)$ divides $\mathfrak t_d$.

For $d>0$ take $k\equiv1+p\pmod{p^2}$ for every $p\le d+1$
and $k\equiv1\pmod p$ for the remaining prime divisors of $l$.
Choose a simultaneous solution $k\ge2$ by the Chinese remainder
theorem. At each contributing prime $k^p-k\equiv-p\pmod{p^2}$,
including $p=2$. Apply Theorem~\ref{coprimeorder} at arity $d+1$.
For this size the stabilization number in that arity is zero,
since every prime of $k$ exceeds $d+1$. Thus maximal integral
order can coexist with immediate divisibility in \eqref{test}.
For $d=0$ all the reduced complex classes vanish and the empty
product is one.
\end{proof}

\subsection{Real and complex permutation bundles over skeleta}\label{ordinaryperm}

Let $\mathcal B_N(n)=(B\Sigma_N)^{(n)}$ in a CW model of finite type.
Write $y_N^{\R}$ for the real permutation bundle on $N$ letters
minus its rank and $y_N=c(y_N^{\R})$ for its complexification.
Removing the constant line gives the same reduced classes from
the standard representation. All orders below are additive orders
in reduced $K^0$ or $\KO^0$, with order one for the zero class.
They are independent of the model. Indeed, by cellular approximation,
an integer kills a universal class on the $n$-skeleton if and only
if it kills every pullback to a finite complex of dimension at
most $n$. The skeleton itself is one such test. We take
$N\ge1$, $n\ge0$ and $d=\lfloor n/2\rfloor$.

\begin{prop}[The universal complex permutation bundle]\label{permorder}
On $\mathcal B_N(n)$ the order of $y_N$ is
\[
             \prod_{p\le N}p^{\lfloor n/(2(p-1))\rfloor},
\]
where the product runs over primes. Consequently $\mathfrak t_d$
is the least positive integer annihilating $[\pi_!\C]-N$ for all
finite $N$-sheeted coverings $\pi$ of finite complexes of dimension
at most $n$, allowing $N$ to vary. It suffices to take $N=d+1$.
\end{prop}
\begin{proof}
\emph{The prime calculation.}
For a principal $C_p$-cover the reduced bundle of sheets is
classified by the reduced regular representation $U=\rho_p-p$.
By Lemma~\ref{cycl} and \eqref{lensring}, on the standard
$n$-skeleton of $BC_p$ its $p$-local coordinate is
\[
       -p\in\lambda\mathcal O/\lambda^{d+1}\mathcal O,\qquad
       v_\lambda(p)=p-1 .
\]
Thus $p^w U=0$ precisely when $(w+1)(p-1)>d$. The order is
$p^{\lfloor d/(p-1)\rfloor}$, including at $p=2$.

\emph{Towers of covers.}
For either real or complex bundles put $y(f)=f_!1-\deg f$ for
a finite covering of constant degree. For coverings
$Y\xrightarrow{g} Z\xrightarrow{f} S$, additivity and composition
of direct image give
\begin{equation}\label{coverformula}
                  y(fg)=f_!y(g)+\deg(g)y(f).
\end{equation}
An integer annihilating the reduced bundle of each step therefore
annihilates that of the composite. The same holds for disjoint
unions of covers of the same base.

Fix a Sylow $p$-subgroup $P\le\Sigma_N$. Over $BP$ the letters
split into orbits $P/H$. Each orbit cover $EP/H\to BP$ is a
tower of principal $C_p$-covers. Indeed, for $H<P$ the fixed
points of $H$ on $P/H$ form $N_P(H)/H$. Their number is positive
and congruent to $[P:H]$ modulo $p$. Lift a subgroup of order $p$
in this quotient to obtain $H\triangleleft H'$ with $[H':H]=p$,
and iterate up to $P$. A singleton orbit contributes zero.

Pull the cover $E\Sigma_N/P\to B\Sigma_N$ back along a test
map $S\to B\Sigma_N$, $\dim S\le n$, and denote the pullback by
$\pi:S'\to S$. All spaces in the pulled-back towers over $S'$
have dimension at most $n$. The prime calculation and
\eqref{coverformula} give the asserted upper bound at $p$ over
$S'$. Transfer back multiplies by $\pi_!1$. Its rank
$[\Sigma_N:P]$ is prime to $p$, and its rank-zero part is
nilpotent by the skeletal filtration. Thus it is a unit locally
at $p$. For $p>N$ the action of $P$ is trivial. The same argument
over $\Q$ proves torsion.

For $p\le N$, restriction to a single $p$-cycle gives exactly $U$
after rank subtraction. Cellular approximation gives sharpness
on $\mathcal B_N(n)$ at every such prime. The universal assertion follows
by classifying the covering and observing that only primes
$p\le d+1$ can contribute.
\end{proof}

\begin{rem}[Two orders on the four-skeleton of $B\Sigma_4$]\label{standardfour}
K{\i}rdar \cite[Section 5]{Kirdar} gives order $24$ for the
reduced standard class as a map to $BU$. Proposition~\ref{permorder}
gives $12$ in complex $K^0$. One can decide this directly on
$\mathcal B_4(4)$. Put $v=[\mathrm{sgn}]-1$ and $\phi=y_4$. The character
values give the relation of \cite[Theorem 1]{Kirdar} as follows.
\[
\begin{array}{c|rrrrr}
\text{cycle type}&1^4&2\,1^2&2^2&3\,1&4\\ \hline
v&0&-2&0&0&-2\\
\phi&0&-2&-4&-3&-4\\
12\phi+7\phi^2+\phi^3-4v-v\phi&0&0&0&0&0
\end{array}
\]
Every reduced complex class starts in filtration two. The determinant
of the permutation action is the sign, so $c_1(\phi-v)=0$. Since
$BSU$ is $3$-connected, $\phi-v$ starts in filtration four. Hence
on this skeleton $\phi^2=v\phi=v^2$, $\phi^3=0$, $v^2=-2v$ and
$4v=v^3=0$. Substitution gives $12\phi=0$. The restrictions to a
transposition and a $3$-cycle have orders $4$ and $3$ respectively.

For $\phi_{\R}=y_4^{\R}$ the answer is $24$. Realification $r_{\R}$
satisfies $r_{\R}c=2$, so $24\phi_{\R}=0$, and its order is a
multiple of $12$ by complexification. Along the transposition test
$\R P^4\to \mathcal B_4(4)$ the class is $L-1$ for the real tautological
line. With $x=w_1(L)$ one has
\[
               w_4(12(L-1))=\binom{12}{4}x^4=x^4\ne0 .
\]
Thus $12\phi_{\R}\ne0$. All these computations concern stable
bundle classes.
\end{rem}

Write
\[
        \alpha(n)=\#\{1\le i\le n:i\equiv0,1,2,4\pmod 8\}.
\]
\begin{cor}[The universal real permutation bundle]\label{realorder}
For $N\ge2$ the order of $y_N^{\R}$ on $\mathcal B_N(n)$ is
\[
          2^{\alpha(n)}
          \prod_{\substack{3\le p\le N\\p\ {\rm prime}}}
                          p^{\lfloor n/(2(p-1))\rfloor}.
\]
For $N=1$ the class is zero. The least common annihilator over
all finite coverings in dimension at most $n$ is
$2^{\alpha(n)-d}\mathfrak t_d$, attained for $N=\max(2,d+1)$.
It equals twice the complex one for $n\equiv1,2,3,4,5\pmod8$
and equals the complex one otherwise.
\end{cor}
\begin{proof}
At odd primes complexification is injective since $r_{\R}c=2$.
At two the prime calculation is Adams's theorem
\cite[Theorem 7.4, with $m=0$]{AdamsVF}. The real reduced regular
class $L-1$ has order $2^{\alpha(n)}$ on $\R P^n$. The tower and
transfer argument of Proposition~\ref{permorder} applies in
$\KO^0$, since direct image, the projection formula and nilpotence
of rank-zero classes on finite complexes hold there as well.
A transposition realizes the entire $2$-part. The comparison
of annihilators follows by counting residues in $\alpha(n)$.
\end{proof}

\subsection{Real tensor powers in odd matrix size}\label{realwords}

Let $e_{k,r}^{\R}$ be the real tensor permutation representation
$(\R^k)^{\otimes r}$ minus its dimension. Complexification gives
$e_{k,r}$. At every odd prime the orders coincide, for all $k$.
At two, complexification and realification by themselves leave
a possible factor of two. We determine it for every odd size.

\begin{thm}[Real tensor order for odd size]\label{realodd}
Suppose $k\ge3$ is odd and $r\ge2$. Put $\lambda=v_2(k-1)$.
On $\mathcal B_r(n)$ the $2$-primary order of $e_{k,r}^{\R}$ is
\[
                         2^{(\alpha(n)+1-\lambda)_+}.
\]
A single transposition detects this entire order. Equivalently,
for $w\ge0$ the first dimension detecting $2^w e_{k,r}^{\R}$
locally at two is the $(\lambda+w)$-th positive integer congruent
to $0,1,2$ or $4$ modulo eight. Together with
Corollary~\ref{order} and Theorem~\ref{coprimeorder} this
determines the integral real order in odd size.
\end{thm}

\begin{proof}
\emph{The filtration.}
Write $i_j$ for the $j$-th positive integer in these residue
classes, so $i_1,i_2,\ldots=1,2,4,8,9,10,12,16,\ldots$.
Let $\mathcal F_j$ in real $K$-theory mean vanishing on the
$(i_j-1)$-skeleton, $j\ge1$. Finite-cover transfer preserves
$\mathcal F_j$ by the lifted cell structure. The product estimate
we need is
\begin{equation}\label{kostep}
             \mathcal F_j\cdot\mathcal F_1\subseteq
                         \mathcal F_{j+1}.
\end{equation}
Indeed, ordinary skeletal filtration shows that the product
vanishes on the $i_j$-skeleton. For $i_j<u<i_{j+1}$ the group
$\KO^{-u}(\mathrm{pt})$ vanishes by real Bott periodicity \cite{Bott}.
The relative groups for the $u$-cells are therefore zero, which
extends vanishing through dimension $i_{j+1}-1$. The argument
applies on all finite skeleta and uses only one reduced factor
in addition to the class in $\mathcal F_j$. All calculations
with the Borel spaces below can be restricted to finite
skeleta, as in Lemma~\ref{atiyah}.

\emph{The transposition.}
The restriction to one transposition is
\[
                   k^{r-2}\binom{k}{2}(L-1).
\]
There are $\binom{k}{2}$ unequal unordered pairs in its two
slots and $k^{r-2}$ choices elsewhere. The coefficient has
valuation $\lambda-1$. Adams's calculation gives the claimed
lower bound and the entire assertion for $r=2$. In particular
$2^w e_{k,2}^{\R}\in\mathcal F_{\lambda+w}$.

\emph{A block of size $2^a$.}
Use the groups $W_a$ of Lemma~\ref{oneblock} with $p=2$ and set
$D_a=e_{k,2^a}^{\R}|_{BW_a}$. We prove by induction on $a$ that
\[
                   2^w D_a\in\mathcal F_{\lambda+w}
                      \qquad(w\ge0).
\]
The case $a=1$ was just proved. For the next step put
$Y=BW_{a-1}$, $K=k^{2^{a-1}}$, and let $E$ be the actual
rank-$K$ inner tensor bundle, so $e=[E]-K=D_{a-1}$.
Write
\[
       \pi: EC_2\times Y^2\longrightarrow
           Z=EC_2\times_{C_2}Y^2\simeq BW_a
\]
for the double cover. Let $e_1,e_2$ be the two pullbacks of
$e$ on the cover. Here $\pr_i:EC_2\times Y^2\to Y$ denotes projection to the
$i$-th copy of $Y$. For an actual bundle $B$ write $P(B)$ for
the descent of its external tensor square with the flip. Use
$\underline K$ for a trivial $K$-plane. Define a class $A$ by
\[
 D_a=[P(E)]-K^2
       =\bigl([P(\underline K)]-K^2\bigr)+K\pi_!e_1+A .
\]
The first term comes from $K$ letters and a single transposition,
so its $2^w$ multiple lies in $\mathcal F_{\lambda+w}$ since
$v_2(K-1)\ge\lambda$. For the transfer term the same estimate
follows from induction on $a$. By $\pi^*\pi_!e_1=e_1+e_2$ we have
$\pi^*A=e_1e_2$.

\emph{The initial estimate for $A$.}
Put $Y_0=Y^{(i_\lambda-1)}$. There $e=0$ by induction. Hence
$E$ and $\underline K$ become isomorphic after adding the same
trivial bundle $\underline h$ on this finite skeleton. To pass to
the square, use the actual bundle identity in $\KO^0$
\[
 [P(B\oplus\underline h)]=[P(B)]+[P(\underline h)]
                              +h\pi_!\pr_1^*[B].
\]
The two mixed summands are interchanged and descend to the
indicated transfer. Subtract the identities for $E$ and
$\underline K$ over $EC_2\times_{C_2}Y_0^2$. Both the difference
of the stabilized squares and the mixed difference vanish.
Thus $A$ restricts to zero there. This subspace contains the
$(i_\lambda-1)$-skeleton of $Z$ in the product-cell model with
free $EC_2$-cells. This proves $A\in\mathcal F_\lambda$.

\emph{Raising the exponent.}
Write $\pi_!1=2+U$, where $U$ is the pullback of $L-1$ from the
outer $BC_2$. For $w\ge1$ the projection formula gives
\[
            2^w A=\pi_!\bigl((2^{w-1}e_1)e_2\bigr)-U\,2^{w-1}A.
\]
Use induction on $a$ for $2^{w-1}e_1$ and induction on $w$ for
$2^{w-1}A$. Both belong to $\mathcal F_{\lambda+w-1}$, while
$e_2$ and $U$ have rank zero. Formula \eqref{kostep} gives
$\mathcal F_{\lambda+w}$ for both terms. This proves the block
estimate.

\emph{All arities.}
On the product of blocks for a Sylow $2$-subgroup of $\Sigma_r$,
expand the tensor class as in Section~\ref{sylow}. Put $2^w$
on a reduced factor of each nonconstant term. This gives
$\mathcal F_{\lambda+w}$ on the subgroup. Pull back the
Sylow cover to a test complex of dimension below
$i_{\lambda+w}$ and transfer back. The sheet bundle of odd
rank is a unit locally at two on this finite complex. Hence the
multiple vanishes up to dimension $i_{\lambda+w}-1$. The
transposition detects it in dimension $i_{\lambda+w}$.
Equivalently it vanishes on $\mathcal B_r(n)$ precisely when
$\alpha(n)<\lambda+w$, proving the order formula.
\end{proof}

\noindent
For example, at $k=5$ a transposition contributes an even
multiple of $L-1$. For every $r\ge2$ the real $2$-primary
orders in dimensions $1,2,4,8$ are $1,2,4,8$, respectively.
The complex ones are $1,1,2,8$. In particular the real and
complex orders can agree again after differing in lower dimensions.

\begin{cor}[One tensor power attains both bounds]\label{bothorders}
For each $n$ and $l\ge2$ there is a size $k\ge2$ prime to $l$
such that at $r=\max(2,d+1)$ the real and complex tensor classes
have respective integral orders
\[
          2^{\alpha(n)-d}\mathfrak t_d
                   \quad\text{and}\quad \mathfrak t_d .
\]
\end{cor}
\begin{proof}
The action on the $k^r$ words gives a homomorphism
$\Sigma_r\to\Sigma_{k^r}$. Thus the two universal permutation
bounds apply by cellular approximation. If $k\equiv3\pmod4$, the transposition alone
attains the full real bound $2^{\alpha(n)}$ at two, as is also
clear directly from its odd coefficient.

Take $k\equiv3\pmod4$, $k\equiv1+p\pmod{p^2}$ for odd primes
$p\le d+1$, and $k\equiv1\pmod p$ for the remaining odd primes
dividing $l$. The Chinese remainder theorem supplies such a $k$.
At all primes $p\le d+1$ one has $v_p(k^p-k)=1$. Apply
Theorem~\ref{coprimeorder} and the preceding calculation at two.
For $d=0$ the complex order is one, and the real formula still
follows from the transposition. The construction concerns additive
orders. The matrix stabilization number for these choices is zero
because every prime divisor of $k$ exceeds $r$.
\end{proof}

\begin{ex}[Which cycle detects the order?]\label{fourcyclecompare}
On the four-skeleta the following entries are the orders of the
restricted \emph{complex} classes. An entry one means vanishing.
\[
\begin{array}{c|rrrr}
 & (12)&(12)(34)&(1234)&(123)\\ \hline
 e_{2,4}&1&2&4&3\\
 e_{3,4}&4&1&2&1\\
 y_4&4&2&4&3
\end{array}
\]
For a permutation of prime order $p$ with $b$ cycles including
fixed letters, $(k^4-k^b)/p$ is the number of free word orbits.
For a $4$-cycle there are $k$ fixed words, $(k^2-k)/2$ orbits
of length two and $(k^4-k^2)/4$ of length four. In
\eqref{lensring} with $q=4$, $d=2$, the reduced representation
of a two-element orbit is $2x+x^2$, and that of a four-element
orbit is $6x+4x^2$. The word classes are therefore
$20x+13x^2$ and $114x+75x^2$, respectively. Use $4x=-6x^2$ and
$4x^2=0$, with $x^2$ of order four. Thus $y_4$ and $e_{2,4}$
have the same order twelve, although the transposition detects
the full $2$-part of the former and none of the latter.
\end{ex}

\subsection{Comparison with Euclidean configuration spaces}\label{confcomparison}

There are two different dimension parameters in the literature.
Let $F(\R^m,N)$ be the ordered configuration space of $N$ distinct
points in $\R^m$ and put
\[
           C_m(N)=F(\R^m,N)/\Sigma_N,\qquad m,N\ge2.
\]
Write $b:C_m(N)\to B\Sigma_N$ for the map classifying the ordering
cover, $\eta_{m,N}=b^*y_N^{\R}$ and $\eta_{m,N}^{\C}=c(\eta_{m,N})$.
Thus $\eta_{m,N}$ is the reduced bundle of the $N$-sheeted cover
that marks one point. The integer $m$ is the ambient Euclidean
dimension. We use $n$ for the dimension of a skeleton, or
equivalently the maximum dimension of a finite test complex.

\topic{Full-space orders in earlier work.}
Cohen, Cohen, Kuhn and Neisendorfer
\cite[Theorem 1.1 and the remarks following it]{CCKN} give the
following stable order on the whole configuration space. Put
\[
     a_{m,N}=2^{\alpha(m-1)}
              \prod_{\substack{3\le p\le N\\p\ {\rm prime}}}
                          p^{\lfloor(m-1)/2\rfloor}.
\]
If $4\nmid m$ the order of $\eta_{m,N}$ is $a_{m,N}$. If $4\mid m$
it is a multiple of $a_{m,N}$ and divides $2a_{m,N}$. In particular
the odd part is exact in every ambient dimension. Their Remark~2
credits earlier prime calculations to S.~W.~Yang.

\topic{An alternative derivation at two.}
The $2$-part of Corollary~\ref{realorder} can already be deduced
from \cite{CCKN} and Adams's calculation. The homotopy fiber of $b$
is $F(\R^m,N)$. It is $(m-2)$-connected, since the excluded
diagonals have codimension $m$ and maps of disks of dimension
less than $m$ can be made transverse to all of them relative to
the boundary. Consequently every map from a complex of dimension
at most $m-1$ to $B\Sigma_N$ lifts up to homotopy to $C_m(N)$,
by obstruction theory. For $n\ge1$ take $m=n+1$ if $4\nmid n+1$.
This gives the desired upper bound $2^{\alpha(n)}$ locally at two.

In the remaining case $n\equiv3\pmod4$, apply this argument in
dimension $n-1$, with $m=n$. Restriction
\[
     \widetilde{\KO}^{\,0}(\mathcal B_N(n))\longrightarrow
     \widetilde{\KO}^{\,0}(\mathcal B_N(n-1))
\]
is injective. The relative group is a sum of copies of
$\KO^{-n}(\mathrm{pt})=0$ by Bott periodicity \cite{Bott}.
Moreover $\alpha(n)=\alpha(n-1)$. The case $n=0$ is immediate
and the transposition test gives the lower bound in every case.
Thus the ambiguity by a factor two in the older full-space
calculation has no effect on the universal skeletal formula.

\topic{First detection on configuration spaces.}
At an odd prime the ambient and skeletal exponents differ.
We can find the least test dimension realizing each successive
power of the prime. For clarity write $o_p(z)$ for the order of
a class after localization at $p$.

\begin{prop}[Orders on configuration-space skeleta]\label{configorders}
For any odd prime $p\le N$, on $C_m(N)^{(n)}$ one has
\[
  o_p(\eta_{m,N})=o_p(\eta_{m,N}^{\C})=
  p^{\min\{\lfloor(m-1)/2\rfloor,\ \lfloor n/(2(p-1))\rfloor\}}.
\]
In particular, for $1\le j\le\lfloor(m-1)/2\rfloor$ the least
dimension detecting $p^{j-1}\eta_{m,N}$ locally at $p$ is
$2j(p-1)$. The same statement holds after complexification.
For the real class one has
\[
            o_2(\eta_{m,N})=2^{\alpha(\min(n,m-1))}
             \qquad\text{if } n\le m-1 \text{ or }4\nmid m .
\]
\end{prop}
\begin{proof}
Use a finite CW model for $C_m(N)$. Such a model of dimension
$(m-1)(N-1)$ follows by taking the free quotient of the
equivariant deformation retract of the ordered configuration
space in \cite[Theorem 3.13]{BlZ}, subdividing first if necessary.
Skeletal orders have the same test interpretation as before.

At an odd prime the two upper bounds come from \cite{CCKN} on
the full space and from Corollary~\ref{realorder} on the target
of $b$. Let $j$ be the smaller exponent. If $j\ge1$, take
\[
                   C_{2j+1}(p)\longrightarrow C_m(N).
\]
Embed $\R^{2j+1}$ in a small ball of $\R^m$ and add $N-p$
distinct points outside the ball. The marked-point bundle pulls
back to the marked-point bundle on the source plus $N-p$ trivial
lines. Its reduced class has $p$-primary order $p^j$ by
\cite[Theorem 1.1]{CCKN}, since the ambient dimension $2j+1$
is odd. The source has a finite model of dimension
$2j(p-1)\le n$. Cellular approximation therefore gives the lower
bound on the indicated skeleton. The case $j=0$ follows from the
upper bound alone. Complexification preserves these orders.

At two, set $h=\min(n,m-1)$. Use an antipodal pair on a small
sphere $S^h\subset\R^m$, with $N-2$ additional fixed points
outside its ball. This gives a map $\R P^h\to C_m(N)$ with
reduced real class $L-1$. Adams's calculation gives the lower
bound. For $n\le m-1$ the universal skeletal bound suffices.
For $n>m-1$ and $4\nmid m$ use \cite[Theorem 1.1]{CCKN}.
\end{proof}

\begin{rem}[The remaining full-space input]\label{renremark}
For $4\mid m$ and $n\ge m$ the upper bound in \cite{CCKN} alone
allows one more factor of two. Ren
\cite[Theorem 5.1 and its proof]{Ren} reports the stable order $a_{m,N}$ on the whole
Euclidean configuration space in this case as well. Using that
full-space value gives the same real formula
$2^{\alpha(\min(n,m-1))}$ in the remaining range, by the preceding
antipodal test. This is the only use of this additional input.
In particular, the universal real order, the tensor applications
and the odd-primary calculation are independent of it.
\end{rem}

\begin{ex}[Orders three and nine]\label{configthree}
On $C_5(3)$ the $3$-primary order is nine by \cite{CCKN}.
Proposition~\ref{configorders} shows that the first factor of
three appears in dimension four and the second in dimension eight.
In particular the reduced class on the four-skeleton is nonzero
at three, but its triple vanishes there. Its triple is detected
on the eight-skeleton. Taking the ambient dimension minus one
as the only test dimension would miss this change.
\end{ex}

\section{Two different obstructions to a coherent choice of degree}\label{away}

\begin{thm}\label{unstable}
Every map of commutative spaces $\N_{\rm disc}\to\Mon$ is zero
on components. In contrast, in $\Mon^{\gp}$ each component can
be represented by a point whose universal permutation operations
are homotopic to constants. Indeed this holds for every point.
\end{thm}
\begin{proof}
If the image of $1$ has grade $a>0$, it is joined to a constant
point of size $k^a$ by connectivity of that grade. In the source
all operations on $1$ are constant. Apply Theorem~\ref{lens} with
initial size $k^a$, a prime $p\mid k$ and $d$ sufficiently large
at $t=0$. The corresponding cyclic operation in the target is
nonconstant, contradicting naturality. The splitting in
Theorem~\ref{split} supplies a map from the discrete grouplike
space $\Omega^\infty H\Z$ meeting every component after completion.
Naturality now gives the second assertion.
\end{proof}

In particular the map from $BC_p$ in Theorem~\ref{lens} is null
within its component after completion, even on the whole infinite
complex. The splitting proves this directly, avoiding any inference
from restrictions to finite subcomplexes. For every fixed finite
$t$, the stabilized map remains nonconstant on some finite lens
space. Thus no one finite stage witnesses this nullhomotopy.

\subsection{The obstruction outside the inverted primes}

One might now try to choose a spectrum section $s:H\Z\to\mathbf M$
whose composite with $f$ is null as a spectrum map. On zeroth
spaces the source is discrete and the target connected, so this
condition is invisible to ordinary maps of spaces. It fails
strongly at the level of spectra.

\begin{lem}\label{strictunit}
No spectrum map $H\Z\to v$ induces a nonzero homomorphism on
$\pi_0$. More precisely, for any prime $q\nmid kl$ the same
statement holds after localization of both spectra at $q$.
\end{lem}
\begin{proof}
First suppose the image of one has degree $a>0$. A negative
degree can be negated. Put $h=k^a$. The map on zeroth spaces
would give a coherent choice of the unit $h$ from a discrete
group. Its cyclic $q$th tensor operation would be constant.
In the target this operation is the permutation vector bundle
$V_{h,q}$ in the component of rank $h^q$, by
Lemma~\ref{powerpair}. On $L_q^{2d+1}$ its reduced class evaluates
to $-q b_q(h)=h-h^q$ under Lemma~\ref{cycl}. This is a nonzero
integer. Choose
\[
                 d\ \ge\ (q-1)v_q(h^q-h).
\]
The class survives modulo $\lambda^{d+1}$ and localization at
$kl$ does not kill it. A map constant in its component has zero
reduced class. This is a contradiction. Theorem~\ref{coprimeorder} shows more. Among all arities the
first possible dimension of a nonzero reduced class locally at
$q$ is exactly $2(q-1)v_q(h^q-h)$, attained at arity $q$.

For the local assertion precompose with $H\Z\to H\Z_{(q)}$ and
multiply the source by a denominator prime to $q$ so the nonzero
image has integral degree. Use the same point from $v$ in the
localized target. We justify that the detected operation remains
nonconstant there. Translate it to the identity component by
the inverse of $h^q$. Its coordinate is
$1+([V_{h,q}]-h^q)/h^q$. The map
$R_{kl}\to\KU_{(q)}$ induces on connected units the localization
of $g'$ at $q$, by homotopy groups. Equivalently the identity
component of $\Omega^\infty v_{(q)}$ identifies with the
rank-one units of $\KU_{(q)}$, compatibly with this map, by the
localized connective-cover sequence. The displayed reduced
coordinate remains nonzero in $q$-local $K^0$. This contradicts
naturality also in the localized case.
\end{proof}

\begin{thm}\label{obstruction}
For any spectrum map $s:H\Z\to\mathbf M$ of nonzero degree,
$f s$ has infinite order. The same holds after localization
at each $q\nmid kl$. In particular the equivalence over degree
in Theorem~\ref{split} cannot identify $f$ with the projection
onto $T$ followed by the forgetful map.
\end{thm}
\begin{proof}
If a nonzero integer multiple of $fs$ vanished, exactness of the
cofiber sequence of Theorem~\ref{introfull} would lift the same
multiple of $s$ to $v$. The map $v\to\mathbf M$ induces the
identity on virtual degree. This contradicts Lemma~\ref{strictunit}.
The local argument is identical. Applying exactness instead to
\eqref{vtriangle} shows that $\partial$ also has infinite order.
\end{proof}

This proves Theorems~\ref{introfull} and \ref{intropower}.
There is no conflict with Lemma~\ref{powerpair}. The twist of a
particular permutation family admits a trivialization. A spectrum
lift of a degree section through $v$ would trivialize the twists
compatibly with \emph{all} additions of degrees and their symmetries.
It would produce a discrete coherent scalar unit, ruled out above.

Here is another formulation of the obstruction. At $q\nmid kl$,
the degree map identifies $\mathbf M_{(q)}$ with $H\Z_{(q)}$,
and $g_l\to g'$ is a $q$-local equivalence. By the map of cofiber
sequences the localized forgetful map identifies with the
localized attaching map $\partial$ under these identifications,
up to the boundary convention. Thus the failure persists where
the connected relative spectrum has disappeared altogether.

\begin{ex}
Take $k=2$, $l=3$. At the inverted size prime two, tensor
interchange is seen on real projective spaces and dies after
group completion. At the outside prime five, the fifth power
of the scalar two has reduced cyclotomic coordinate $2-2^5=-30$.
Its valuation at $1-\zeta_5$ is four. The lens space $L_5^9$
already rules out a coherent lift of degree one to the localized
unit spectrum. These are tests in different targets.
\end{ex}

\subsection{The degree splitting can be ambiguous}

\begin{prop}\label{ambiguity}
If $2\mid k$, there are at least two distinct homotopy classes of
spectrum sections of $d$. They cannot be distinguished by their
underlying maps of ordinary zeroth spaces.
\end{prop}
\begin{proof}
Tensor lines give an infinite loop map from $K(\Z,2)$ to the
connected units of integral $\KU$. Indeed the one-dimensional
unitary groupoid is closed under tensor product with its symmetries,
and the multiplicative class map restricts to it. On $\pi_2$ the
map is an isomorphism by the Hopf line calculation. Thus the first
Postnikov projection of $\tau_{\ge1}\gl(\KU)$ splits as a map of
spectra. Take cofibers of localization at $k$. By Section~\ref{stable},
$T$ has a retract $\Sigma^2 H(\Z[1/k]/\Z)$, hence a retract
$\Sigma^2 H(\Q_2/\Z_2)$.

There is a nonzero stable operation
\[
 H\Z\xrightarrow{\mathrm{red}_2}H(\Z/2)
 \xrightarrow{\mathrm{Sq}^2}\Sigma^2 H(\Z/2)
 \longrightarrow \Sigma^2 H(\Q_2/\Z_2),
\]
where the last arrow includes the order-two subgroup. Follow by
the connecting operation for $\Z_{(2)}\to\Q\to\Q/\Z_{(2)}$ and
reduce modulo two. By naturality of Bocksteins and the Adem relation
the composite is $\mathrm{Sq}^1\mathrm{Sq}^2\mathrm{red}_2
=\mathrm{Sq}^3\mathrm{red}_2$. On $\R P^\infty\times\R P^\infty$
take the integral Bockstein of $xy$ for the degree-one generators.
Its reduction is $x^2y+xy^2$, whose third square is its nonzero
ordinary square.

Writing the split target as $H\Z\oplus T$, section classes form a torsor for $[H\Z,T]_{\Sp}$.
Adding this operation through the retract changes the section.
On zeroth spaces a map from a discrete set is determined up to
homotopy by components.
\end{proof}

\subsection{The space of degree sections}\label{allsections}

We now determine the whole ambiguity, including at odd primes.
Write $D_p=\Q_p/\Z_p$, and let $\mathsf{Sec}$ be the homotopy fiber
over the identity of
$\Map_{\Sp}(H\Z,\mathbf M)\to\Map_{\Sp}(H\Z,H\Z)$.
This is a space of spectrum sections with the homotopy over degree included.

\begin{thm}[Classification of splittings]\label{sections}
There is exactly one component of $\mathsf{Sec}$ whose image under
$f$ becomes null after inverting the primes outside $P_k$.
Using it as origin, the component group and the higher homotopy
groups have the following descriptions. The entries are products
over $p\mid k$ of the groups in the right column.
\[
\begin{array}{c|l}
 i&\text{factor at }p\\\hline
 0&2\Z_p\oplus D_p[2]\\
 2&\Z_p\oplus D_p\\
 4,6,8,\ldots&\Q_p\\
 i\text{ odd}&0
\end{array}
\]
The space is noncanonically a product of the corresponding
Eilenberg--Mac Lane spaces, including the discrete factor.
The forgetful map distinguishes all section classes as spectrum maps.
The coordinates in the table need choices. The distinguished
component does not.
\end{thm}

\begin{proof}
By \eqref{degtri} and Theorem~\ref{split}, the section space is
a torsor for $\Omega^\infty F(H\Z,T)$, where $F$ denotes the
function spectrum. Write a subscript $S$ for localization retaining
the primes in $S=P_k$. The map
\[
 [H\Z,T]\longrightarrow[H\Z,(W_l)_S]
\]
is injective. Indeed $T=T_S$ up to equivalence, and the kernel
comes from $[H\Z,g'_S]=0$ since $g'_S$ is rational and connected.
All brackets here are stable. By the same rational argument the
identity degree lifts locally through $v_S$ (the obstruction
lands in $[H\Z,\Sigma g'_S]$). Its image in $\mathbf M_S$ has
null forgetful map. Adjust any global section by the difference
from this local section, possible since $[H\Z,T]\to[H\Z,T_S]$
is an isomorphism. This proves existence and uniqueness on components,
as well as detection. Theorem~\ref{obstruction} still applies to
this distinguished class at every outside prime $q\nmid kl$.

\smallskip
\noindent\emph{Reduction to periodic coefficients.}
Let $E=\KU^\wedge_p=\lim_a\KU/p^a$ and
$K_p=\cof(E\to E_{\Q})$. The $p$-summand of $T$ is equivalent to
\begin{equation}\label{primarycoords}
             \Sigma^2 HD_p\ \oplus\ \tau_{\ge4}K_p .
\end{equation}
Indeed split off the line summand as above. The remaining
four-connective unit spectrum is $bsu_\otimes$. We use the
Adams--Priddy theorem in its prime-local infinite loop form
\cite[Theorem 4.1]{DMP}: it becomes equivalent to
$bsu_\oplus=\tau_{\ge4}\KU$ after localization at $p$.
Apply the cofiber of rationalization to that localized splitting.
The completion square from $\KU_{(p)}$ to $E$ induces an
equivalence on these cofibers, since
$\Q/\Z_{(p)}\to D_p$ is an isomorphism. Passage to the
four-connective part in this calculation is justified by homotopy
groups: the cofiber on four-connective inputs maps to the periodic
cofiber, is four-connective and agrees in every degree at least four.
No compatibility of Adams--Priddy choices at different primes is needed.

\smallskip
\noindent\emph{Maps into the periodic cofiber.}
We claim $F(H\Z,E)=0$. Snaith's theorem \cite{Snaith} constructs
$\KU$ by inverting Bott on $\Sigma^\infty_+\C P^\infty$.
The mod-$p$ Pontryagin ring of $\C P^\infty$ is divided power,
by dualizing the primitive first Chern class. Thus the degree-two
Hurewicz image has zero $p$th power. Inverting it gives zero,
so $H\mathbb F_p\wedge\KU=0$. Hence $p$ acts invertibly on
$H\Z\wedge\KU$. On the $\KU$-module $\KU/p^a$, multiplication
by $p^a$ is null. Indeed restriction along the bottom unit determines
a module endomorphism by the cofiber sequence and $\pi_1(\KU/p^a)=0$.
Free module adjunction now kills the entire function spectrum
$F(H\Z,\KU/p^a)$. Pass to the inverse limit.

Consequently $F(H\Z,E_{\Q})\to F(H\Z,K_p)$ is an equivalence.
Its degree $i$ group is $\Q_p$ for even $i$ and zero for odd $i$,
since $(H\Z)_{\Q}=H\Q$. This argument uses maps of spectra,
including operations invisible on the homotopy of the target.
Merely listing $\pi_*K_p$ would miss the rational source of these maps.

\smallskip
\noindent\emph{The bottom two cells.}
Let $C_\eta$ be the stable cone of the Hopf map
$\eta:S^1\to S^0$. The unit extends uniquely up to homotopy to
$C_\eta\to H\Z$. Its cofiber has no homotopy below degree three,
as follows from $\pi_1 C_\eta=0$. Also
\[
 H_0(H\Z;\Z)=\Z,\qquad H_1(H\Z;\Z)=0,\qquad H_2(H\Z;\Z)=\Z/2 .
\]
Indeed build $H\Z$ from $C_\eta$ by killing the remaining
positive homotopy, starting in degree two. The degrees on the
top cell of the attaching maps of the three-cells generate
$2\Z$, by the cone sequence and the order of $\eta$. Higher
cells leave the displayed groups unchanged. Since $D_p$ is
injective, the line term of \eqref{primarycoords} thus contributes
$D_p[2]$ in degree zero and $D_p$ in degree two only, among
nonnegative degrees.

Put $L=\tau_{[0,3]}K_p$. It has $D_p$ in degrees zero and two.
For maps from $\Sigma^i H\Z$, $i\ge0$, we can replace $K_p$
by its connective cover. Use the triangle
\[
 \tau_{\ge4}K_p\to\tau_{\ge0}K_p\to L.
\]
The Postnikov triangle of $L$ and the preceding homology calculation
give $[\Sigma H\Z,L]=0$, $[\Sigma^2 H\Z,L]=D_p$ and zero
for higher suspensions. The map in degree two is the surjection
$\Q_p\to D_p$ by evaluation on the bottom generator. Exactness
gives all the positive entries for the second term of
\eqref{primarycoords}. In degree zero we need the kernel of
$\Q_p\to[H\Z,L]$.

Restriction $[H\Z,L]\to[C_\eta,L]$ is injective by the connectivity
of the cofiber above. On $C_\eta$, maps into $L$ identify with
maps into $K_p$ by the two cell dimensions. The rational representative
of $x\in\Q_p$ has character $(x,0)$ there, since it factors through
$H\Q$ and has only the bottom rational coordinate. Its image vanishes
precisely when it lifts to $E$. Identify $C_\eta$ with the twice
desuspended reduced $\C P^2$. In the rational character coordinates
the completed integral lattice on it is
\[
            \Z_p(1,1/2)+\Z_p(0,1).
\]
Indeed the reduced Hopf line and its square give an integral basis
before completion, with these characters after the Bott shift.
Completion on this finite complex just completes the free lattice
(the odd group is zero). Hence $(x,0)$ lifts exactly for
$x\in 2\Z_p$. This proves the table. The factor of two describes
an actual subgroup of the rational coordinate, although abstractly
$2\Z_2\cong\Z_2$.

Finally $F(H\Z,T)$ is an $H\Z$-module by precomposition using
multiplication. Its connective cover splits noncanonically as a
product of shifted ordinary homology spectra. To see this, use a
length-one free resolution of each homotopy group. Lift its free
generators into the module in the required degree and choose
nullhomotopies for the relations. The resulting maps from the
resolution cofibers induce an isomorphism on homotopy from their
sum. The sum maps equivalently to the product by increasing
connectivity. Taking zeroth spaces proves the assertion.
\end{proof}

For instance $k=3$, $l=2$ gives a torsor for $\Z_3$ on components.
All these choices agree up to homotopy on ordinary zeroth spaces. Their localized
underlying twists distinguish them as coherent choices. Uniqueness
of a distinguished component does not pick a point with contractible
choice, as its second homotopy group already shows.

\section{Finite sets and the relative sphere spectrum}\label{sets}

The comparison after group completion has a finite-set analogue.
We prove it first, independently of the more delicate fixed-size
assertion in the next section. Let $\Cat^{\rm set}_{m,l}$
have standard sets of cardinalities $b=ml^a$, with arrows of
multiplicity $t=l^h$ the bijections $[b]\times[t]\to[bt]$
modulo relabelling $[t]$. Composition multiplies the multiplicities.
Cartesian product gives the graded tensor structure. Linearization
uses permutation matrices and sends a bijection $u$ to conjugation
by its matrix following the standard amplification. Relabelling
does not affect this algebra embedding.

Use superscript $\sg$ for analogues with $\sg[1/l]$ in place of
$R_l$ and $\sg[1/(kl)]$ in place of $R_{kl}$. In particular
$g_l^\sg$ is the connected units spectrum, $v^\sg$ keeps the
components $k^\Z$ after both localizations, and
$T^\sg=\cof(g_l^\sg\to g_{kl}^\sg)$. Let $\mathbf M^\sg$ denote
the group completion spectrum of $\coprod_n B\Cat^{\rm set}_{k^n,l}$.

\begin{thm}\label{setthm}
Linearization gives a map of cofiber sequences
\[
\begin{array}{ccccccc}
g_l^\sg&\longrightarrow& v^\sg&\longrightarrow&\mathbf M^\sg&
 \longrightarrow&\Sigma g_l^\sg\\
\downarrow&&\downarrow&&\downarrow&&\downarrow\\
g_l&\longrightarrow&v&\longrightarrow&\mathbf M&\longrightarrow&W_l .
\end{array}
\]
The outside comparisons come from the unit of complex $K$-theory.
Virtual degree splits off $\mathbf M^\sg$ with connected complement
$T^\sg$. A splitting of the matrix degree can be chosen compatibly
with linearization. No nonzero degree choice on the finite-set
side makes its forgetful map coherently trivial.
\end{thm}
\begin{proof}
The grid proof of Theorem~\ref{unitbar} applies with $\Sigma_b$
in place of $U(b)$. All prefix permutations and comparison shuffles
commute with linearization. Write $P^{\rm set}$ for the bar monoid
of multiplicities and $M^{\rm set}$ for the corresponding union of permutation classifying spaces, restricted here to sizes $k^nl^a$, $n,a\ge0$.
Group completion of the bar is the cofiber of the group completion
map between these two monoids.

We give the details identifying that map. For either the unitary
or the permutation groupoid take all sizes in the free multiplicative
monoid on $l$, or on $k,l$ together. Map its classifying space by
the additive class map to the corresponding components of the
localized units, allowing arbitrary integer exponents in the target.
For permutations this uses multiplicative Barratt--Priddy--Quillen
\cite{BPQ,GMMO}. Linearization preserves sums, products and the
distributivity isomorphisms, and gives the unit of complex
$K$-theory since the sphere is initial among commutative ring spectra.

The resulting map induces an equivalence on group completions.
Indeed telescope by multiplication by $l$ or $kl$, respectively.
Its powers are cofinal for inverting all size labels. At a fixed
virtual label the sizes tend to infinity. Before coefficient
localization the additive class map in the permutation case is a
homology isomorphism in each fixed degree for sufficiently large
size, by symmetric group stability and the Barratt--Priddy--Quillen
theorem. In the unitary case use stable range and Bott periodicity.
The maps to the additive infinite loop spaces commute with the
telescope transitions, which there are multiplication by the
integer, since a product with a fixed set is an additive sum of
copies. On those infinite loop spaces, telescoping and comparing
to the corresponding telescope after coefficient localization
gives a weak equivalence on each virtual label by homotopy groups.
In the localized target the transitions are already equivalences.
Thus the original telescope compares by a homology equivalence.
The group completion theorem now gives a homology equivalence
between grouplike commutative spaces, bijective on components.
It is a weak equivalence by the homology Whitehead theorem for
simple spaces, applied on components. This argument does not
assert that the original permutation telescope itself is simple.

It follows that the top cofiber can be computed using units of ranks
$l^\Z$ and $k^\Z l^\Z$ respectively. Restricting these to ranks
one and $k^\Z$ leaves the cofiber unchanged: on zeroth groups
the quotient is the same, and on connected covers neither term
changes. Explicitly, map the two restricted spectra into the
unrestricted ones and use the exact sequences. The same comparison
downstairs agrees with Section~\ref{stable}. Indeed inclusion of the
normalized bar into \eqref{normalized} gives precisely these inclusions
on group completion. For the larger bar its first-variable group
completion is obtained by inverting $k$ (multiplication by $l$ is
already invertible), by the telescope argument above. This proves
compatibility, including the cofiber boundaries.

For the sphere version $T^\sg$ is supported at primes of $k$,
since positive homotopy of the connected units localizes with
the sphere. After localization at this set of primes the connected
cover of $v^\sg$ is rational and in fact zero, by finiteness of
positive stable stems. The proof of Theorem~\ref{split} applies.
Composing any resulting section with linearization gives a matrix
section, since the degree comparison is the identity. If a nonzero
degree choice upstairs had trivial composite with the upper boundary,
the same would hold downstairs, contrary to Theorem~\ref{obstruction}.
\end{proof}

For $i\ge2$ the group $\pi_i T^\sg$ is the sum of the primary
parts of the stable stem $\pi_{i-1}\sg$ at primes dividing $k$.
Indeed the localization map on each positive finite stem is
surjective, with kernel precisely those parts (after first inverting
$l$). Also $\pi_1 T^\sg=0$. The comparison to $T$ involves the
map on \emph{cofibers}. It cannot be calculated just by observing
that the unit kills positive finite stems in torsion-free complex
$K$-groups.

There is already a finite-stage consequence independent of any
calculation of stems. On a standard set of size $k$ the universal
tensor operation is given by permutation of the letters in words.
It linearizes to Lemma~\ref{powerpair}. Therefore all the
nonvanishing tests in Theorem~\ref{lens} hold on the set side too.
They give lower bounds there. We do not assert the same upper
bound. In particular no positive degree can be chosen by a map
of commutative spaces from the discrete monoid before completion
on that side either.

\subsection{Which degree splittings come from finite sets?}

Write $\mathsf{Sec}^\sg$ for the space of degree sections of
$\mathbf M^\sg$. For a commutative ring spectrum $A$ put
$W(A)=\Sigma\tau_{\ge1}\gl(A)$. This is the two-connective cover
of the Picard spectrum $\pic(A)$, since loops at the free line
are the units. Let $\mu_{p-1}\subset\Z_p^\times$ denote the
Teichmüller subgroup, trivial at two.

\begin{thm}\label{rigid}
Linearization gives a bijection
$\pi_0\mathsf{Sec}^\sg\to\pi_0\mathsf{Sec}$. With origins specified
by local vanishing of the forgetful maps at $P_k$, both sides
identify via the boundaries below with
$\prod_{p\mid k}(\Z_p^\times/\mu_{p-1})$.
The space $\mathsf{Sec}^\sg$ has contractible components.
Thus every matrix splitting comes from a unique finite-set splitting
up to homotopy, whereas higher families need not lift.
\end{thm}
\begin{proof}
The localization argument of Theorem~\ref{sections} gives a unique
locally normalized sphere component as well, since the localized
connected cover of $v^\sg$ vanishes. This produces a local lift of
degree one through $v^\sg$. Uniqueness with vanishing boundary
then uses exactness and $[H\Z,(g^\sg_{kl})_{P_k}]=0$. Other
sections can have nonvanishing boundary. The normalized component
maps to the matrix origin.
For $B=\sg,\KU$ put $A=B^\wedge_p$. The $p$-primary relative
summand maps to $W(A)$ by forgetting and completing. This induces
an isomorphism on homotopy classes of maps from $H\Z$. Indeed
the summand is the fiber of $W(B)_{(p)}\to W(B)_{\Q}$ by primary
decomposition (the same argument applies to the sphere). The
rational target has no groups in degrees zero and one.
The cofiber of $W(B)_{(p)}\to W(A)$ vanishes for the sphere.
For $\KU$ it is rational in degrees at least three, with no lower
groups, since $\Z_p/\Z_{(p)}$ is uniquely divisible by density
at $p$ and invertibility of other primes. Apply the two exact
sequences. For the sphere even the map of spectra from the primary
summand to $W(A)$ is an equivalence.

The connected-cover triangle gives a boundary
\[
 \delta_A:\Z_p^\times=[H\Z,H(\Z_p^\times)]\to [H\Z,W(A)]
\]
from $\gl(A)\to H(\Z_p^\times)\to W(A)$. It is natural for the
unit map of completed rings. Both boundaries are surjective
with kernel $\mu_{p-1}$, as we now prove.

\smallskip
\noindent\emph{Sphere.}
We use Carmeli's computation \cite[Corollary 1.2 and Theorem A]{Carmeli}
of the strict Picard spectrum
$\tau_{\ge0}F(H\Z,\pic(\sg^\wedge_p))\simeq
\Sigma H(\mathbb F_p^\times)$. In particular degree-one evaluation into
$\Z_p^\times$ is injective with image $\mu_{p-1}$. To see the
evaluation assertion directly from the order $p-1$, the inclusion
$H\mu_{p-1}\to H(\Z_p^\times)$ lifts to $\gl(A)$ since its
obstruction goes to the $p$-local $W(A)$ and its source vanishes
at $p$. Thus all $p-1$ scalar values occur.

Apply maps from $H\Z$ to
\[
 W(A)\to\pic(A)\to\tau_{\le1}\pic(A).
\]
Maps from $\Sigma H\Z$ to the last spectrum form $\Z_p^\times$,
and maps from higher suspensions vanish. The boundary is $\delta_A$
up to the uniform sign convention by passing to one-connective
covers. Exactness proves the claim and gives
$[\Sigma^i H\Z,W(A)]=0$ for $i>0$.

\smallskip
\noindent\emph{Complex $K$-theory.}
Now put $E=A=\KU^\wedge_p$. Rezk's height-one logarithm
$\ell:\gl(E)\to E$ \cite[Theorem 1.9]{Rezk} acts on scalar units
by $p^{-1}\log(u^p/\psi^p u)=(1-1/p)\log_p(u)$, with logarithm
zero on torsion. Its image is $2\Z_p$, with kernel the torsion
units. Indeed logarithm identifies $1+p\Z_p$ with $p\Z_p$ at
odd primes and $1+4\Z_2$ with $4\Z_2$ at two. On $\pi_{2j}$
for $j>0$ the square-zero formula gives $1-p^{j-1}$, since
$\psi^p$ acts by $p^j$ on a reduced Bott class. Thus $\ell$
induces an equivalence on four-connective covers.

By the vanishing $F(H\Z,E)=0$ proved above,
$[H\Z,\tau_{\ge0}E]=[H\Z,\Sigma\tau_{\ge0}E]=0$ (the negative
truncation lies in degrees at most $-2$). The additive truncation
boundaries for $b=1,4$ are therefore isomorphisms
\[
 [H\Z,\tau_{[0,b-1]}E]\longrightarrow[H\Z,\Sigma\tau_{\ge b}E].
\]
For $b=1$ the left side is $\Z_p$. For $b=4$, evaluation on
$\pi_0$ injects it into $\Z_p$ since $H^2(H\Z;\Z_p)=0$ by the
integral homology calculation and universal coefficients. Its
image is exactly $2\Z_p$. For necessity restrict to $C_\eta$.
The truncated map there lifts uniquely as a class into $E$ by
dimension. Its rational top coordinate is zero since truncation
retains degree two and the truncated map factors through $H\Z$.
Use the lattice of Theorem~\ref{sections}. For sufficiency the
obstruction lies in $H^3(H\Z;\Z_p)$ by the degree-two Postnikov
invariant. This group is $\Z_p/2$ by universal coefficients,
since $H_2(H\Z;\Z)=\Z/2$ and $H_3(H\Z;\Z)$ is torsion by
rationalization. This proves the image claim.

On connected units the line splitting gives
$\tau_{\ge1}\gl(E)\simeq\Sigma^2 H\Z_p\oplus B_4$ with
$B_4=\tau_{\ge4}\gl(E)$. Indeed the map from integral connected
units induces completion by the coefficient calculation (it is
an equivalence modulo every $p^a$ and the target is complete by
its Postnikov tower). Hence
\[
 [H\Z,W(E)]\cong H^3(H\Z;\Z_p)\oplus[H\Z,\Sigma B_4].
\]
Consider the map on this group induced by the suspended logarithm
on connected covers, with target $[H\Z,\Sigma\tau_{\ge1}E]\cong\Z_p$.
It kills the torsion summand. On the second summand it identifies
that group with $2\Z_p$. Indeed use the four-connective equivalence
and compare the two additive boundaries by truncation, which on
the left induces the evaluation just computed. By naturality for
the zeroth truncation, the composite with $\delta_E$ is precisely
the scalar logarithm. This accounts for the full second coordinate.
Only the two-primary torsion test remains.

At two, $\delta_E(-1)\ne0$. Otherwise $-1$ would lift to a
spectrum map from $H\Z$ to $\gl(E)$, forcing its binary operation
on $\R P^2$ to be constant. Normalize that operation on a scalar
$u$ by dividing by $u^2$. It is multiplicative in $u$ by naturality
of the operation for the infinite loop addition from the product,
which here is multiplication of units. Its values lie in the group
of rank-one classes on $\R P^2$, of exponent two. Since
$-1/7\equiv1\bmod 8$ is a square in $\Z_2^\times$, the test
for $-1$ equals that for seven. For seven the sign summand of
the tensor square has multiplicity $21$. It detects the nonzero
reduced class on $\R P^2$, also after completion and division
by $49$. This proves the assertion. The torsion kernel of the
scalar logarithm is $\mu_{p-1}$ at odd primes and $\{1,-1\}$ at
two. The extra test proves the desired surjectivity and kernel.

Naturality of both boundary isomorphisms proves the bijection.
The vanishing of the higher sphere groups gives the assertion
on components as spaces, in contrast to Theorem~\ref{sections}.
\end{proof}

Here finite sets enter as the input category. A spectrum section
on group completion carries infinitely many coherences. No degree-one spectrum section can arise by completing a map
from the discrete nonnegative degrees into the uncompleted monoid.

\begin{ex}
For $k=2$, the component parameter is the full $\Z_2^\times$.
The sign $-1$ accounts for the order-two ambiguity of
Proposition~\ref{ambiguity} by uniqueness of the nonzero torsion
element. For $k=3$ the parameter is $\Z_3^\times/\{1,-1\}$.
Every individual splitting comes from finite sets, yet already a
two-sphere of matrix splittings representing a nonzero element of
$\Z_3\oplus D_3$ cannot come from a two-sphere of finite-set
splittings. This distinction concerns families of spectrum maps.
\end{ex}

\begin{cor}[A strict units consequence]
Let $E=\KU^\wedge_p$. There is a noncanonical equivalence
\[
 \tau_{\ge0}F(H\Z,\gl(E))\simeq
 H\mu_{p-1}\ \oplus\ \Sigma H\Z_p\ \oplus\ \Sigma^2 H\Z_p .
\]
\end{cor}
\begin{proof}
The line summand of connected units contributes $\Z_p$ in degree
two only, by universal coefficients in degrees at most two.
For the remaining summand $B_4$, use Rezk's equivalence with
$\tau_{\ge4}E$. For $i\ge0$, vanishing of $F(H\Z,E)$ gives
\[
 [\Sigma^i H\Z,B_4]\cong
 [\Sigma^{i+1}H\Z,\tau_{[0,3]}E].
\]
Indeed connective truncation of $E$ does not affect these
positive source degrees or degree zero. The right group is
$\Z_p$ for $i=1$ and zero otherwise by the two Postnikov groups
and $H^1(H\Z;\Z_p)=0$. Thus connected units contribute nothing
in degree zero. The full degree-zero group is exactly the kernel
of $\delta_E$. Split the resulting connective $H\Z$-module as
in Theorem~\ref{sections}.
\end{proof}

For comparison, Lawson \cite[Example 7]{Lawson} uses the logarithm
in studying adjunction of roots. His vanishing
$[H(\Z/p),\Sigma\gl(E)]=0$ also follows here. Indeed
$[H\Z,\Sigma\gl(E)]=0$ by surjectivity of $\delta_E$ and
$H^1(H\Z;\Z_p^\times)=0$. Now use the cofiber of $p$ on
$H\Z$ and divisibility by $p$ of $\mu_{p-1}$.

\section{Linearization and Adams's complex invariant}\label{adams}

The map on cofibers in Theorem~\ref{setthm} has a classical
description. Choose compatible boundary signs and a Bott generator.
For $j\ge1$ let
\[
 e_{\C}:\pi_{2j-1}\sg\longrightarrow\Q/\Z
\]
be Adams's complex $e$-invariant \cite{Adams}. Simultaneously
reversing the mapping-cone convention changes a sign below.
For a group $A$, write $A[P_k^\infty]$ for its subgroup of
elements killed by a power of $k$.

\begin{thm}\label{einvariant}
Under the homotopy identifications above, the homomorphism
$\pi_{2j}T^\sg\to\pi_{2j}T$ induced by linearization is,
up to boundary sign,
\[
 (\pi_{2j-1}\sg)[P_k^\infty]\xrightarrow{\ e_{\C}\ }
               \Z[1/k]/\Z\subset\Q/\Z .
\]

At fixed size $m$ prime to $l$, the image on $\pi_{2j}$ of
$B\Cat^{\rm set}_{m,l}\to X_m$, written inside
$m^{-1}\Z/\Z$ by $a\mapsto a/m$ for integral representatives,
is exactly
\[
                     e_{\C}\big((\pi_{2j-1}\sg)[m]\big).
\]
\end{thm}

\begin{proof}[Proof of the stable assertion]
For $E=\sg$ or $\KU$, consider the map of connected unit spectra
for $E[1/l]\to E[1/(kl)]$. The loop space of the zeroth space
of its cofiber is the homotopy fiber on connected unit spaces.
On underlying pointed spaces translate one to zero additively.
The resulting arrow is the map on zero components of the additive
infinite loop spaces. This translation is natural for the ring
unit. In particular on positive homotopy groups of the cofiber
in degrees $i\ge2$ we can use
\[
 \pi_i\cof(E[1/l]\longrightarrow E[1/(kl)]) .
\]
Indeed these groups are $\pi_{i-1}$ of the fiber and the based
positive groups use only the indicated components. We make no
additive identification of the unit spectra themselves.

Map the localized cofiber calculation to the rational one as follows.
First omit the auxiliary inversion of $l$ by mapping the pair
$(E,E[1/k])$ to the pair above. In positive even degrees this
induces an isomorphism for both theories, by the coefficient
sequences and coprimality. Now map $(E,E[1/k])$ to $(E,E_{\Q})$.
On the sphere side the boundary identifies the source with the
$P_k$-primary part of the odd stem and the rational cofiber group
with the whole odd stem, since positive rational stems vanish.
On the complex side the map is inclusion of the displayed fraction
group into $\Q/\Z$.

We recall why the rational cofiber comparison is the complex
$e$-invariant. Represent $\alpha$ by a stable map
$S^{2j-1}\to S^0$, and write $C_\alpha$ for its stable cone.
Extend the unit to $u:C_\alpha\to\KU$, possible since odd
coefficients vanish. The rational bottom projection
$r:C_\alpha\to\sg_{\Q}$ extending rationalization is unique
up to homotopy by the vanishing rational stems. The difference
$u_{\Q}-1_{\Q}r$ (where $1_{\Q}$ denotes the rational unit)
is a rational Bott coefficient on the top cell. Modulo integral
coefficients this is the mapping-cone definition of $e_{\C}$:
the rational Chern character of the extension has bottom coefficient
one and that coefficient on top. Changing the extension adds an
integer.

The map of cofiber sequences from $S^0\to C_\alpha$ to
$\sg\to\sg_{\Q}$ given by $\id,r$ induces on the quotients
a lift $S^{2j}\to\sg_{\Q}/\sg$ of $\alpha$ up to sign.
Applying the unit and reducing modulo integral $K$-theory sends
this lift to the negative of the difference just computed, since
$u$ is integral. More explicitly, compare the two maps of pairs
$(S^0,C_\alpha)\to(\KU,\KU_{\Q})$ with the same bottom unit
and middle arrows $1_{\Q}r,u_{\Q}$. The second factors through
the identity pair of $\KU$ and induces zero on quotients. Their
difference factors through the top cell, giving the claimed
coefficient modulo $\Z$. There is no ambiguity from homotopies
on the bottom cell, since $\pi_1\KU_{\Q}=0$. This proves the
assertion.
\end{proof}

For completeness we give the fixed-size comparison used to pass
from stable stems back to finite sets. This is the sign-cover
argument of \cite{LAB}. It is needed only for the fixed-size
assertion of Theorem~\ref{einvariant}.

\begin{lem}\label{fixedset}
Put $E=\sg[1/l]$. The normalized bar comparison for permutations
identifies $B\Cat^{\rm set}_{m,l}$ with
$(\Omega^\infty E)_m//\GL(E)_1$, compatibly with linearization.
\end{lem}
\begin{proof}
Use the grid and \eqref{normalized} with permutation groups.
The comparison of multiplicity monoids after group completion was
proved in Theorem~\ref{setthm}. Telescoping the first variable by
$l$ again leaves the bar unchanged by translation. The telescope
maps to the union of the components of labels $ml^z$ by a homology
equivalence. This follows by the additive stability argument
there, applied to the sizes $ml^a$. The comparison is a map of right
multiplicity modules up to coherent homotopy: telescope the class
map on both sides, then invert the stage-zero equivalence on the
localized side. Taking the bar gives a homology equivalence by its
skeletal filtration. The remaining change of acting monoid and
normalization are equivalences as in Lemma~\ref{localize}.

For fundamental groups invert the arrows and use the standard
successive amplifications as a tree. Every arrow is a standard
amplification followed by a permutation; moving permutations
past a standard arrow replicates them diagonally. The remaining
relations kill permutations of the multiplicity labels. Indeed
these are exactly the ambiguity in writing an arrow in standard
form, and the formula for composition respects these relations.
In all sufficiently large stages their normal closure contains
the alternating group, since a nonidentity multiplicity permutation
is not central and the alternating group is simple there.
Replication raises sign to the $l$th power, and a multiplicity
transposition has sign $(-1)^{ml^a}$. Hence only sign can remain,
and it defines a character exactly for even $m$ and odd $l$.
In this case the answer is $\Z/2$, and otherwise it is zero.
The orbit sequence gives the same result in the target, the
cokernel of $m$ on $\pi_1 E$. The class map sends a transposition
to stable sign, hence gives the isomorphism.

In the exceptional case the universal double cover of the target
restricts to the universal cover on each first-variable component:
the orbit map on $\pi_1$ is zero and the map from the fiber
induces the isomorphism there. On large permutation stages these
are the alternating-group covers. The alternating stability
comparison with the universal cover of the corresponding component
of $\Omega^\infty\sg$ is a homology isomorphism in a range
tending to infinity \cite[Theorem 5.2]{RW}. Replication by odd
$l$ preserves sign. The universal covers of the sphere components
telescope to the localized cover by homotopy groups. Thus the
first-variable comparison also gives homology equivalence on
the indicated covers. On each bar term a pulled-back covering is
determined by restriction to the first-variable vertex, by the
simplex contraction. Taking products and using the skeletal
filtration again gives homology equivalence on the universal
covers of the bars. Whitehead completes the proof.
\end{proof}

\begin{proof}[Proof of the fixed-size assertion of Theorem~\ref{einvariant}]
Loop the two fixed-size homotopy quotients. The loop spaces are
fibers of the orbit maps, which after additive translation are
multiplication by $m$ on zero components. As above this identifies
the comparison in degree $2j$ with the map
\[
             \pi_{2j}(\sg/m)\longrightarrow\pi_{2j}(\KU/m).
\]
Inverting $l$ has no effect on these cofibers. The sphere boundary
surjects onto $(\pi_{2j-1}\sg)[m]$. Compare multiplication by
$m$ on each spectrum with rationalization by the square having
left vertical map the identity and right vertical map rationalization
followed by division by $m$. On complex cofibers this is the
injection $\Z/m\hookrightarrow\Q/\Z$, $a\mapsto a/m$.
On sphere cofibers it gives the boundary identification used above.
Naturality proves the formula.
\end{proof}

\begin{ex}[Two Hopf maps]
The stable complex Hopf map has cone the desuspended reduced
$\C P^2$. The reduced tautological line has Chern character
$x+x^2/2$ with a suitable generator. Thus the value is $1/2$,
and the first positive matrix group receives exactly its subgroup
of order two when $m$ is even, and zero otherwise.

For the stable quaternionic Hopf map $\nu$, use the corresponding
desuspension of $\mathbb H P^2$. The reduced complex rank-two
tautological class has character $x+x^2/12$, where $x=-c_2$.
Thus the complex invariant is $1/12$ up to sign. In particular
$\pi_3\sg=\Z/24$ generated by $\nu$ gives a useful distinction.
At $m=3$ the image on $\pi_4$ has order three, and at $m=8$
it has order four. At $m=2$ it is zero, since the element killed
by two is $12\nu$. These statements use the complex invariant;
the real refinement can distinguish additional two-primary
information. We use the classical low-stem calculation here.
For the cone invariant see \cite{Adams}.
\end{ex}

The result interprets an old secondary invariant using a concrete
operation, sending finite sets to matrix algebras on their complex
permutation spaces. The spectrum statement concerns positive
homotopy groups. It does not assert that the linearization spectrum
map is determined by these groups.

\subsection{Unbounded orders detected by permutation matrices}

We include the classical Thom calculation so the required lower
bound does not depend on the exact order theorem for the image
of the stable $J$-homomorphism.

\begin{cor}\label{unbounded}
For every $p\mid k$, the image of linearization on positive
homotopy groups of connected group completion contains elements
of order $p^a$ for every $a\ge1$. For odd $p$ one may take
degree $2j$ with $j=(p-1)p^{a-1}$. For $p=2$ and $a\ge2$ one
may take $j=2^{a-1}$. For $p=2$, $a=1$, take $j=1$.
In particular no nonzero integer annihilates the comparison of
connected spectra.
\end{cor}
\begin{proof}
Take a complex bundle $V$ of sufficiently large rank on $S^{2j}$
representing the reduced Bott generator after subtraction of the
rank. Write $u$ for a generator of top integral cohomology,
chosen so that $\mathrm{ch}_j(V)=u$. This normalization follows
by taking the external product of $j$ reduced Hopf lines.
The Thom space has two reduced cells. After removing the bottom
dimension by desuspension the attaching map is the stable $J$
of the underlying real clutching map, by the construction which
glues the two trivial disk bundles along the equator and compactifies
the fibers. Call this element $\alpha_j$.

The complex Thom class extends the bottom Bott generator.
Relative to the ordinary Thom class its Chern character is
\[
                  \prod_b\frac{1-e^{-x_b}}{x_b}
\]
for the formal Chern roots $x_b$. For a line this follows by
restricting along the universal zero section. The two Euler
classes have characters $1-e^{-x}$ and $x$, and $x$ is a
non-zero-divisor on the universal base. Multiplicativity and the
splitting principle prove the formula. Write $B_h$ for the
Bernoulli numbers with $B_1=-1/2$. Logarithmic differentiation
and integration at zero give
\[
 \log\frac{1-e^{-x}}x
       =\sum_{h\ge1}\frac{B_h}{h\,h!}x^h.
\]
Only $\sum_b x_b^j=j!u$ contributes in positive degree on the
sphere, and $u^2=0$. Consequently the cone calculation gives
\[
                    e_{\C}(\alpha_j)=\pm B_j/j\pmod\Z .
\]
For even $j$ divisible by $p-1$, von Staudt--Clausen gives
$v_p(B_j)=-1$. In the indicated degrees the $p$-part of the
fraction therefore has order $p^a$. Take the $p$-primary component
of $\alpha_j$ in the finite stable stem. Its image under
Theorem~\ref{einvariant} is that primary fraction up to sign.
The remaining case follows from the complex Hopf map.
\end{proof}

For instance an order-nine value at three occurs in degree twelve,
since $j=6$ and $B_6/6=1/252$. It occurs at some finite size $3^b$
by the fixed-size formula, taking $3^b$ to annihilate the
three-primary source element. The order of the value gives a lower
bound on the size. It need not determine the least possible size,
as the example of $\nu$ illustrates.

The numerical $J$-calculation itself is classical. The relative
construction gives a geometric interpretation of its fractions
by passing from finite sets to matrix algebras and retaining the
trivialization after localization.

\subsection{Exact image and least size}

Two further classical inputs give the minimum size in every degree.
We use the order-two elements of Adams and the Adams conjecture
proved by Quillen. A denominator bound alone can give the wrong minimum.

\begin{thm}\label{exactimage}
For $j\ge1$ and $m$ prime to $l$, the permutation image on
$\pi_{2j}X_m$ is the unique subgroup of order $\prod_p p^{b_p}$
given below. Write $a=v_p(m)$. For odd $p$,
\[
 b_p=\begin{cases}
 \min(a,1+v_p(j))&p-1\mid j,\\
 0&\text{otherwise}.
 \end{cases}
\]
At two, set $\epsilon=1$ for $j\equiv2\pmod4$ and zero otherwise.
Then
\[
 b_2=\begin{cases}
 \min(a,1)&j\equiv1\pmod4,\\
 0&j\equiv3\pmod4,\\
 \max(0,\min(a,2+v_2(j))-\epsilon)&j\text{ even}.
 \end{cases}
\]
For the connected completion retain just $p\mid k$ and let $a$
tend to infinity.
\end{thm}
\begin{proof}
By Theorem~\ref{einvariant} it suffices to compute $e_{\C}$ on
the subgroup killed by $p^a$ in the odd stable stem. Its image
is cyclic. We work one prime at a time.

For $u$ prime to $p$, apply the stable $p$-local Adams operation
$\psi^u$ to an extension of the unit on the two-cell cone.
It fixes the bottom and multiplies the rational top coordinate
by $u^j$. The difference comes from the integral local top group.
Thus $(u^j-1)e_{\C}=0$ locally. At odd $p$ take a primitive
root modulo $p^2$. The valuation of $u^j-1$ is zero unless
$p-1\mid j$, when it is $h=1+v_p(j)$ by binomial expansion.
In the latter case the complex Thom calculation gives a $J$-class
whose value has order $p^h$ locally.

We need control of the order of the class itself. For even $j$,
Quillen's theorem \cite[Theorem 1.1]{Quillen}, applied on $S^{2j}$,
kills the localized real $J$-image by $u^j-1$. Indeed the theorem
kills $J((\psi^u-1)y)$ after inverting $u$, and the operation
acts by $u^j$ on the free real Bott group, as seen by complexifying.
Here we use the clutching description of stable spherical fibrations
on the sphere. The complex example belongs to this image by
realification. Its primary component therefore has exactly the order
of its value at odd $p$. Taking multiples proves the odd-prime formula.

For odd $j$ at two, complex conjugation bounds the order by two.
If $j\equiv3\pmod4$, the bottom unit on the cone extends in real
$K$-theory since $\pi_{2j-1}KO=0$. The rational real top group
vanishes, so complexification gives zero invariant. If
$j\equiv1\pmod4$, Adams constructs an element $\mu_{2j-1}$
of order two with complex value $1/2$ \cite[Theorem 12.13]{Adams}.
This includes the Hopf case.

Finally let $j$ be even at two. Use the real cone invariant measured
in units of the real top Bott generator. This is defined since
$\pi_{2j-1}KO=0$. It is additive by the usual cone argument
\cite[Sections 3 and 7]{Adams}. Explicitly, extend the unit on
the cone with two top cells attached by the two given maps, then
pull back along the cone map induced by the pinch defining their sum.
The two rational top coefficients add modulo the integral lattice.
Complexification multiplies this invariant by $2^\epsilon$, by
the real Bott coefficient table. Applying $\psi^3$ to the real
extension as above bounds the order of the real value by
$2^h$, where $h=v_2(3^j-1)=2+v_2(j)$. On elements killed by
$2^a$ this gives the stated upper bound after complexification.

Let $z$ be the real $J$ of a real Bott generator. By Quillen with
$u=3$ its two-primary order divides $2^h$. Realification on the
top Bott group multiplies by $2^{1-\epsilon}$ up to sign, since
complexification followed by realification doubles. Consequently
$2^{1-\epsilon}e_{\C}(z)$ has two-primary order
$2^{1+v_2(j)}$ by the complex Thom calculation. Hence the complex
value of $z$ has two-primary order $2^{h-\epsilon}$ and its real
value has order $2^h$ there. The primary component of $z$ itself
has order exactly $2^h$. Multiplying it by
$2^{\max(0,h-a)}$ attains the claimed bound. Combining primary
components proves the result. Each primary stem is finite, so
the unrestricted primary image is the eventual one.
\end{proof}

\begin{cor}[Minimum size]\label{minimum}
Suppose a fraction of order $n$ is in the completed image in
degree $2j$, in the coordinates of Theorem~\ref{einvariant}.
Among all $m$ prime to $l$ the least size realizing it by
permutations is $2n$ if $n$ is even and $j\equiv2\pmod4$,
and $n$ otherwise. The realizing sizes are exactly the multiples
of that minimum coprime to $l$. Along $k^b$ take the first divisible power.
\end{cor}
\begin{proof}
For each prime require $b_p\ge v_p(n)$ in the table. At two
in the exceptional case this costs one extra factor of two.
Membership in the completed image guarantees both the capacity
bounds and coprimality with $l$.
\end{proof}

Thus the order-nine fraction above occurs already at size nine
when $3\nmid l$. In degree four the fraction $1/2$ first occurs
at size four for odd $l$. In degree six every permutation image
is zero, even though $\pi_6 X_m=\Z/m$.

\section{Matrix-indexed suspension coordinates}\label{coordinates}

The universe supplies both complements and operations, but they
serve different purposes. In an orthogonal spectrum, $V\subset W$
gives suspension by the one-point compactification of $W\ominus V$.
One might try to use a representation sphere for the centralizer,
requiring the sphere of a tensor product to be the smash of the
two spheres. Even on isomorphisms there is a restriction.

\begin{prop}
Suppose a continuous strong symmetric monoidal functor on the
groupoid of matrix algebras and their star isomorphisms takes values
in finite-dimensional real inner product spaces and linear isometric
isomorphisms, with direct sum as product. Then the image of every
object is zero. The same holds restricting to powers of any one size.
\end{prop}
\begin{proof}
Let $V$ be the image at $n>1$ and $d=\dim V$. At $n^r$ the image
identifies with $V^{\oplus r}$. The resulting action of $\PU(n^r)$
on it is trivial for large $r$. Indeed a nonzero Lie algebra map
would be injective by simplicity, whereas $n^{2r}-1>rd(rd-1)/2$.
Continuous Lie group homomorphisms are smooth and the source is
connected. But the inner automorphism interchanging the first two
tensor factors must act by interchange of two copies of $V$,
impossible unless $d=0$. At size one the dimension equals twice itself.
\end{proof}

This concerns actual finite-dimensional symmetric coordinates.
It says nothing against using virtual objects, parametrized spectra,
or a structure with extra suspension factors. For example there is
a concrete enriched indexing category as follows.

For a full matrix algebra $B$, take the real space
\[
 V(B)=\{b=b^*\in B:\operatorname{tr}(b)=0\}
\]
with inner product given by normalized trace. Unital embeddings
are isometries on these spaces. Over $\Emb(B,C)$ put the vector bundle
\[
                     D_i=V(C)\ominus iV(B).
\]
The fiber is generally larger than the traceless part of the
centralizer. Use its Thom space as a based morphism space
$\mathcal J(B,C)$, with a single basepoint if there are no embeddings.
Composition uses $D_{ji}=D_j\oplus jD_i$ for composable embeddings
$i,j$. These fiberwise isometries give continuous maps on Thom
spaces since the bases are compact and squared norms add. The
direct-sum formula for three maps gives strict associativity.

A based enriched functor on $\mathcal J$ is thus a matrix-indexed
diagram with maps $S^{D_i}\wedge E(B)\to E(C)$ continuous in
$i$. Restricting an orthogonal spectrum along $V$ gives such a
functor. For tensor products one has an orthogonal decomposition
\[
 V(B\otimes C)=V(B)\oplus V(C)\oplus(V(B)\otimes_{\R}V(C)).
\]
Indeed the Hermitian part in each factor is the orthogonal sum
of the scalar and traceless parts. Tensoring orthonormal bases
gives an orthonormal basis of the Hermitian part of the product
by dimension. Remove the scalar. Relative to the inclusion of
$B$, the full complement is $(\R\oplus V(B))\otimes V(C)$.

For a commutative orthogonal ring spectrum $E$ the restricted
diagram therefore has operations
\[
 S^{V(B)\otimes V(C)}\wedge E(V(B))\wedge E(V(C))
                       \longrightarrow E(V(B\otimes C)).
\]
First multiply at the orthogonal sum, then use the structure map
with the mixed complement. For $r$ factors the target coordinate
splits over all nonempty subsets of the factors. The extra
suspension is the sum of terms indexed by subsets of size at least
two. Both bracketings for three factors give the three pair terms
and the triple term. Substitution just regroups the same summands.
Compatibility follows from the associativity, symmetry and suspension
axioms with the corresponding permutations of sphere coordinates.

We have not asserted a stable model structure on all such diagrams
or an equivalence between their stabilization and $\mathbf M$.
The latter is obtained by making tensor degrees invertible in a
space of flags. Suspension by vector spaces is a separate operation.

\subsection{What the invertible structure maps classify}

There is a precise answer if the diagram already takes values in
spectra. This version explains why restricting the allowable sizes
is important even after ordinary suspension has been inverted.

Let $I$ be the topological category of any chosen list of matrix
sizes, with all unital embeddings between them. Restrict
$\mathcal J$ to that list. Work with homotopy-coherent spectrally
enriched diagrams, using the suspension spectra of its based
morphism spaces. In particular the action consists of maps
\[
 \Sigma^\infty\mathcal J(B,C)\wedge E_B\longrightarrow E_C
\]
with the composition, unit and associated coherences. Call the
diagram invertible along embeddings when every fiber map
$S^{D_i}\wedge E_B\to E_C$ is an equivalence. Here a sphere
acting on a spectrum denotes its suspension spectrum.

\begin{thm}[Desuspension of the indexing category]\label{desuspend}
Desuspending the values by $V(B)$ identifies these invertible
diagrams with local systems of spectra on $BI$. More explicitly,
their infinity category is equivalent to $\operatorname{Fun}(BI,\Sp)$,
where the space $BI$ is viewed as an infinity groupoid. In particular:
\begin{enumerate}
\item For all sizes, evaluation at the scalar algebra is an equivalence
with spectra.
\item For sizes $ml^a$, the answer is local systems of spectra on
$X_m$, equivalently spectra with homotopy-coherent action of
$\Aut(D_{m,l})$.
\end{enumerate}
These are ordinary homotopy actions. No genuine equivariant
stabilization is implicit.
\end{thm}
\begin{proof}
Over the embedding space there is a canonical isometry
\[
 V(B)\oplus D_i\longrightarrow V(C),\qquad (v,w)\mapsto i(v)+w.
\]
On Thom spaces it gives a based homeomorphism
\[
 S^{V(B)}\wedge\mathcal J(B,C)
   \cong S^{V(C)}\wedge\Emb(B,C)_+ .
\]
For two composable embeddings the iterated formula is
$(v,w,z)\mapsto ji(v)+j(w)+z$. Thus the identifications agree
with composition, using the symmetry to arrange the summands.
The same calculation applies to longer strings.

Write $E_B=S^{V(B)}\wedge F_B$ by invertibility of sphere spectra.
The displayed homeomorphisms identify the action maps on $E$,
after cancelling $S^{V(C)}$, with
\[
            \Sigma^\infty_+\Emb(B,C)\wedge F_B\longrightarrow F_C.
\]
For full coherence one can apply this cancellation to every word
of composable morphism objects. The intermediate spheres telescope
by evaluation with their inverses. Composition agrees by the
isometry above, and units agree by the triangle identities of
sphere duality. Equivalently this is conjugation of a spectral
category by a family of invertible objects. The inverse tensors
each $F_B$ with $S^{V(B)}$. The formulas also transport natural
transformations and their homotopies. By the tensor and mapping
space adjunction for spectra, the resulting diagrams are exactly
coherent functors from $I$ to spectra.

The invertibility condition now says that every arrow maps to an
equivalence. Such functors factor, with their full mapping spaces,
through the groupoid completion of $I$, which is its classifying
space. For all sizes there is an initial scalar object. For the
restricted sizes use Theorem~\ref{introflags} and
Proposition~\ref{ambient}.
\end{proof}

\paragraph{Multiplication in these coordinates.}
For an external product across grades, transport a map
$F_B\wedge F_C\to F_{B\otimes C}$ back to the suspended values.
The required extra sphere is exactly $S^{V(B)\otimes V(C)}$.
The subset decomposition above gives this assertion simultaneously
for all arities. Thus one may formulate compatible symmetric
products on the desuspended local systems, then transport them
to the diagrams. No arbitrary identifications of commutants with
standard matrix factors are needed.

\paragraph{The distinguished example.}
The same argument works in $R_l$-modules. Pull the universal
oriented line with section on $Y_l(m)//U_l$ back along the flag
comparison. It gives a local system $F$ of invertible modules on
$B\Cat_{m,l}$ with a map from the constant $R_l$. Resuspension
gives a matrix-indexed module with structure equivalences and
a compatible map from $B\mapsto S^{V(B)}\wedge R_l$. On
desuspension this map has rank $m$. All grades multiply by the
symmetric comparison. This example relates the indexing question
directly to the earlier relative spectrum construction.

\subsection{Starting with based spaces}

There is a precise stabilization for which the preceding answer
also follows from based diagrams. We specify the order of the
operations. Write $\mathcal A$ for homotopy-coherent modules over
the small based enriched category $\mathcal J$ in pointed spaces,
using smash product. Use derived enrichment throughout. Write $L_B$
for the free diagram on the pointed zero-sphere at $B$, so
$L_B(C)=\mathcal J(B,C)$. Write $\widehat L_B$ for its suspension
spectrum in the stabilization $\Sp(\mathcal A)$.

\begin{cor}\label{based}
Stabilize $\mathcal A$ by ordinary spectrum objects, then take the
stable localization at all maps
\[
             S^{D_i}\wedge\widehat L_C\longrightarrow\widehat L_B
                 \qquad (i:B\to C)
\]
given by composition. The answer is $\operatorname{Fun}(BI,\Sp)$.
\end{cor}
\begin{proof}
Limits and colimits of these modules are objectwise. For limits
use the cotensor description of the action, and for colimits use
preservation by smashing. Hence evaluation of a spectrum object
gives spectra $E_B$. For a pointed space $K$ the cotensor
$\operatorname{Map}_*(K,-)$ commutes with loops and acts levelwise
on spectrum objects as $F(\Sigma^\infty K,-)$. Thus the adjoint
action maps assemble into
\[
 E_B\to F(\Sigma^\infty\mathcal J(B,C),E_C).
\]
This correspondence is reversible by taking levels of spectra.
It respects coherence since the same adjunction applies to each
smash of a string of morphism spaces, compatibly with composition
and insertion of identities. This identifies spectrum objects
and their mapping spaces with the spectral diagrams above. The
suspension spectra of free diagrams correspond to free spectral
diagrams by the evaluation adjunction.

The module categories are presentable (use the free diagram monad
on families, given by sums of smash products with morphism objects).
Stable localization at the indicated set and all its shifts exists
\cite{HA}. By enriched Yoneda its local objects are exactly those
for which $E_B\to F(S^{D_i},E_C)$ is an equivalence for every $i$.
Theorem~\ref{desuspend} finishes the proof.
\end{proof}

One embedding for each nonempty ordered pair suffices. A path
between embeddings trivializes the complement bundle along the
path up to a choice of coordinates, so the equivalence condition
propagates. Each embedding space is connected by unitary conjugacy.
For the chain of sizes $ml^a$ one can even use just the consecutive
standard inclusions, by composition. The localization is performed
after stabilization. A theory imposing space-level adjoint
equivalences first would need a separate comparison.

\section{Further questions}

\paragraph{Beyond a single tensor permutation class.}
Theorem~\ref{firstdim} shows that some cyclic subgroup detects
the first nonzero restriction of each $p^w e_{k,r}$ for $p\mid k$.
For which integral linear combinations of the $e_{k,r}$ at fixed
arity does the same statement hold? Here several different word
representations can contribute in the same filtration degree.
Cancellation on the cyclic tests could leave a class on a
noncyclic Sylow subgroup. Even determining the first arity where
such cancellation is possible would clarify the scope of the
calculation.

\paragraph{Real tensor permutations.}
For a given $k,r,n$ the order of $e_{k,r}^{\R}$ is the complex
order or twice that order, by complexification and realification.
Theorem~\ref{realodd} decides between these possibilities
for every odd size in arity at least two. For even sizes, when
does the additional factor of two occur? In particular, can
one detect it on cyclic subgroups at the same dimension?
The divisibility condition \eqref{test} in this paper still
concerns complex matrix algebras.

\paragraph{Lifting families.}
Theorem~\ref{rigid} answers the lifting question for individual
splittings. A connected family parametrized by a CW complex lifts
up to homotopy exactly when its matrix classifying map is null
in its component, since the source component is contractible.
Theorem~\ref{sections} expresses the obstruction by ordinary
cohomology after choices. Can these classes be described by
finite flag constructions, independently of a decomposition
of an $H\Z$-module?

\paragraph{Geometric representatives.}
A map into a finite flag space in \eqref{fin} only uses actual
matrix subalgebras in one ambient matrix algebra. It need not give
a global subalgebra bundle of one fixed size. Describing sharp
bounds on ambient size or on the length of flags needed to
represent a relative trivialization would retain information
lost on group completion. The lens space calculation measures
a different minimum, the number of constant tensor factors needed
to trivialize an already specified family.

\paragraph{Status and AI disclosure.}
This research draft was developed with assistance from OpenAI's
ChatGPT in formulating questions, constructing and checking
arguments, searching the literature and preparing the text.
This assistance included the development of the stabilization
argument, finite numerical tests and the comparison of permutation
bundles with earlier work on configuration spaces. The results are presented
for independent mathematical review. The discussion of earlier
work identifies the specific contribution proposed here and
makes no claim of bibliographic priority.

\end{document}